\documentclass[10pt,a4paper,reqno,oneside]{amsart}

\usepackage{amsrefs}
\usepackage{amsmath,amssymb,amsthm,mathtools,bm,mathrsfs}
\usepackage{array,booktabs,longtable,url,multicol}
\usepackage{enumerate,enumitem,graphicx}
\usepackage{xcolor}

\usepackage{todonotes,tikz-cd,extarrows}
\usepackage[a4paper]{geometry}
\usepackage[unicode,linktoc=all]{hyperref}

\definecolor{ReferenceTeal}{RGB}{0,91,99}
\hypersetup{
  colorlinks=true,
  linkcolor=ReferenceTeal,
  citecolor=ReferenceTeal,
  urlcolor=ReferenceTeal,
  bookmarksdepth=2
}

\allowdisplaybreaks
\setlist[enumerate]{listparindent=\parindent,parsep=0pt,itemindent=24pt,leftmargin=0pt}

\definecolor{red}{rgb}{1,0,0}
\definecolor{green}{rgb}{0,1,0}
\definecolor{blue}{rgb}{0,0,1}
\definecolor{refkey}{gray}{.625}
\definecolor{labelkey}{gray}{.625}
\definecolor{AuthorBlue}{RGB}{0,0,200}

\providecommand{\corollaryname}{Corollary}
\providecommand{\examplename}{Example}
\providecommand{\lemmaname}{Lemma}
\providecommand{\propositionname}{Proposition}
\providecommand{\theoremname}{Theorem}
\providecommand{\definitionname}{Definition}
\providecommand{\remarkname}{Remark}
\providecommand{\notationname}{Notation}

\theoremstyle{plain}
\newtheorem{thm}{\protect\theoremname}[section]
\newtheorem{prop}[thm]{\protect\propositionname}
\newtheorem{cor}[thm]{\protect\corollaryname}
\newtheorem{lem}[thm]{\protect\lemmaname}
\theoremstyle{definition}
\newtheorem{example}[thm]{\protect\examplename}
\newtheorem{defn}[thm]{\protect\definitionname}
\newtheorem{remark}[thm]{\protect\remarkname}

\AtBeginDocument{}

\makeatletter
\newcommand{\be}{\begingroup\eqnarray\@ifstar{\nonumber}{}}

\makeatother

\newcommand{\GL}{\mathrm{GL}}

\newcommand{\A}{\mathbf{A}}
\newcommand{\K}{\mathbf{K}}

\newcommand{\f}{\mathbf{f}}

\newcommand{\h}{\mathbf{h}}
\newcommand{\s}{\mathbf{s}}

\newcommand{\Fq}{\mathbb{F}_q}
\newcommand{\Fqq}{\mathbb{F}_{q^2}}

\newcommand{\LC}{\operatorname{LC}_{\tau}}

\newcommand{\Sgn}{\operatorname{Sgn}}

\newcommand{\PP}{\mathbb P}
\newcommand{\OO}{\mathcal O}

\DeclareMathOperator{\Spec}{Spec}

\DeclareMathOperator{\diag}{diag}
\DeclareMathOperator{\coker}{coker}

\title[The moduli space for Drinfeld modules]{The moduli space for Drinfeld modules\\ on the projective line with a degree-two point removed}
\author{Chuangqiang Hu}
\address{School of Mathematics, Sun Yat-Sen University, Guangzhou, China}
\email{huchq5@mail.sysu.edu.cn}
\author{Ze-Dong Huang}
\address{School of Mathematics, Sun Yat-Sen University, Guangzhou, China}
\email{huangzd6@mail2.sysu.edu.cn}
\author{Lishan Yu}
\address{Beijing Institute of Mathematical Sciences and Applications, Beijing, China}
\email{lishany@bimsa.cn}
\begin{document}

\begin{abstract}
Let $\A$ be the coordinate ring of the projective line over $\Fq$ with a closed point of degree two removed.
We study rank-$r$ Drinfeld $\A$-modules in generic characteristic.
On each leading-coefficient branch, a unique alternating factorization of a $2\times2$ matrix attached to the motive yields an explicit parametrization by ordered sequences of twisted polynomials.
The degrees of these polynomials define a stratification of the coarse moduli space indexed by compositions of $r$ into odd parts.
The stratum of type $(1,\ldots,1)$ is a dense open torus of dimension $r-1$.
The closure of each stratum consists precisely of the strata obtained by merging consecutive parts in groups of odd size.
The ordered factors determine and are determined by the isomorphism class of the associated periodic chain of vector bundles with Frobenius and distinguished generator.
\end{abstract}


\maketitle
\setcounter{tocdepth}{2}
\tableofcontents

\section{Introduction}
\newtheorem{drintrothm}{Theorem}
\renewcommand{\thedrintrothm}{\Alph{drintrothm}}

The explicit construction of Drinfeld modules is closely related to the study of their moduli spaces.
We consider both problems in arbitrary rank over the coordinate ring of the projective line over $\Fq$ with a closed point $P_\pi$ of degree two removed.

Rank-one formulas for Drinfeld modules over rings other than $\Fq[T]$ were developed by Dummit--Hayes, Bae--Kang, and Green--Papanikolas \cites{DummitHayes94,BaeKang95,GreenPapanikolas18}.
For the projective line with a point of arbitrary degree removed, Hu--Huang--Yau give rank-one factorizations \cite{HHY26}*{Theorems~4.24 and~4.27}.
In the degree-two case considered here, Bassa--Beelen--Nguyen \cite{BBN}*{Section~6} compute a rank-two example in finite characteristic for $q=2$.
In generic characteristic, Hu--Huang \cite{HuHuang24}*{Theorem~4.4 and Lemma~4.6} give a complete normalized rank-two family, and Hu--Zhu \cite{HZ25}*{Theorems~2.3 and~2.4} describe a representative in terms of a $j$-invariant.

In generic characteristic, an alternating matrix factorization gives explicit parameters in every rank.
On each leading-coefficient branch over an algebraically closed field, a module in a chosen coordinate corresponds to a unique sequence of nonzero twisted polynomials $f_1,\ldots,f_m$ supported in odd powers of Frobenius, with $\sum_i\deg_\tau f_i=r$.
In rank two both factors are linear, and on the branch studied by Hu--Huang the ratio of their coefficients is a constant multiple of $j$ by \eqref{eq:rank-two-j-comparison}.
In rank three the factorization consists of either three linear factors or a single cubic factor.
In general the ordered degrees, called the \emph{factorization type}, define locally closed strata of the coarse moduli space.
The closure of each stratum consists precisely of the strata obtained by merging consecutive parts in groups of odd size.

The ordered factors $f_1,\ldots,f_m$ also admit a geometric construction.
They can be recovered from the Frobenius action on a periodic chain of vector bundles associated with the motive.
Conversely, they determine the chain with its Frobenius action and distinguished generator up to isomorphism.

Our starting point in higher rank is the passage from a Drinfeld module to its motive \cites{Drinfeld74,Anderson86,Hartl17}.
For an elliptic coordinate ring with a rational point removed, Hu--Huang--Zhao \cite{HHZ26}*{Theorem~4.1 and Proposition~4.2} use a motive relation in rank two.
Here the two degree-one ideals associated with $0$ and $\infty$ give a companion relation in every rank.
As Example~\ref{ex:proper-tau-submodule} shows, this relation can define an effective motive of the prescribed rank and dimension even when the distinguished vector generates only a proper submodule over the twisted polynomial ring.
The criterion below identifies generation with the invertibility of the $2\times2$ matrix whose factorization yields the parameters $f_i$.

\subsection{Reconstruction from the ideal polynomials}

Let $\pi(t)=(t-\zeta)(t-\zeta^q)$ be the monic irreducible quadratic defining $P_\pi$, with $\zeta\in\Fqq\setminus\Fq$.
Put
\[
  \A=\Gamma(\PP^1_{\Fq}\setminus\{P_\pi\},\OO),\qquad
  x=\frac{1}{\pi(t)},\qquad y=\frac{t}{\pi(t)}.
\]
The generators $x,y$ of $\A$ satisfy $y^2-\mathrm{Tr}(\zeta)xy+\zeta^{q+1}x^2-x=0$.
In a chosen coordinate, a Drinfeld $\Fq[T]$-module is determined by $\phi_T$ alone.
A rank-$r$ Drinfeld $\A$-module is determined by two commuting twisted polynomials $\phi_x,\phi_y$ of degree $2r$ satisfying this relation.

Let $\theta$ be transcendental over $\Fq$, put $K_\theta=\Fqq(\theta)$, and take the generic characteristic $\iota$ given by $t\mapsto\theta$.
Let $L$ be an algebraically closed extension of $K_\theta$.
Write $\A_L=\A\otimes_{\Fq} L$ and use the rule $\tau\ell=\ell^q\tau$ for $\ell\in L$ in $L\{\tau\}$.
Fix $r\geqslant1$ and $\eta\in\{\zeta,\zeta^q\}$.
The branch indexed by $\eta$ consists of the rank-$r$ modules satisfying
$\LC(\phi_y)=\eta^{q^r}\LC(\phi_x)$.

We use the nonprincipal ideals $I_\infty=(x,y)$ and $I_0=(\zeta^{q+1}x-1,y)$, related by $tI_\infty=I_0$.
For a Drinfeld $\A$-module $\phi$ and a nonzero ideal $I\subseteq\A$, let $\phi_I$ be the monic generator of $\sum_{a\in I}L\{\tau\}\phi_a$.
If $\s$ denotes the distinguished generator of the motive $M_\phi=L\{\tau\}\s$, Corollary~\ref{cor:ideal-polynomial-relation} gives
\[
   t\cdot(\phi_{I_\infty}\s)=\eta\phi_{I_0}\s.
\]

Conversely, let $P_\infty,P_0\in L\{\tau\}$ be monic of degree $r$ satisfying
\[
    \eta\,\partial P_0=\theta\,\partial P_\infty\ne0,
\]
where $\partial P$ denotes the constant term of $P$.

Let $M$ be the free $\A_L$-module with basis $\s,\tau\s,\ldots,\tau^{r-1}\s$, where $\tau$ acts $\A$-linearly and $q$-semilinearly over $L$, subject to the relation
\[
    P_\infty\s=\frac{\eta}{t-\eta}(P_0-P_\infty)\s.
\]
Here $(t-\eta)^{-1}=y-\eta^q x\in\A_L$.
Denote by $\Phi:M^{(1)}\to M$ the linearization of $\tau$, and put
\[
H=\begin{pmatrix}
\eta P_0 & \zeta^{q+1}P_\infty\\
-P_\infty & \eta P_0-\mathrm{Tr}(\zeta)P_\infty
\end{pmatrix}.
\]

\begin{drintrothm}\label{thm:A}
The pair $(M,\Phi)$ is an effective $\A$-motive of rank $r$ and dimension one.
It comes from a rank-$r$ Drinfeld $\A$-module on the branch $\eta$ with distinguished generator $\s$ if and only if $H$ has a two-sided inverse in $\operatorname{Mat}_2(L\{\tau\})$.
\end{drintrothm}

In this case, $P_\infty=\phi_{I_\infty}$ and $P_0=\phi_{I_0}$, and these two polynomials determine $\phi$ uniquely in the chosen coordinate (Corollary~\ref{cor:ideal-polynomial-bijection}).

\subsection{The ordered factors}

To parametrize the invertible matrices in Theorem~\ref{thm:A}, put
\[
    V_\eta=\begin{pmatrix}-\eta^q&-\eta\\1&1\end{pmatrix},
    \qquad W=V_\eta^{-1}HV_\eta.
\]
If $R_1,R_2$ are the row sums of $W$, then
\[
    P_\infty=(\eta-\eta^q)^{-1}(R_2-R_1).
\]
A twisted polynomial is called \emph{odd} (resp.\ \emph{even}) if it is supported in odd (resp.\ even) powers of $\tau$.
By Proposition~\ref{prop:parity-form}, $W$ has even diagonal entries and odd off-diagonal entries.
Its first row has degree less than $r$ and its second row has degree $r$, where
\[
    \deg_\tau(a,b):=\max\{\deg_\tau a,\deg_\tau b\},
    \qquad \deg_\tau 0:=-\infty.
\]

For $f\in L\{\tau\}$, put
\[
    E_{21}(f)=\begin{pmatrix}1&0\\f&1\end{pmatrix},\qquad
    E_{12}(f)=\begin{pmatrix}1&f\\0&1\end{pmatrix},
\]
and let $\mathsf E_i$ denote $E_{21}$ for odd $i$ and $E_{12}$ for even $i$.
Moreover, the inverse of $\mathsf E_i(f)$ is $\mathsf E_i(-f)$.
Whenever $H$ is invertible, Proposition~\ref{prop:alternating-factorization} gives a unique factorization
\[
    W=\diag(k,\ell)\,\mathsf E_1(f_1)\cdots\mathsf E_m(f_m),
\]
where $k,\ell\in L^\times$ and $f_1,\ldots,f_m$ are nonzero odd twisted polynomials.
Taking inverses gives
\[
    H^{-1}=V_\eta\,\mathsf E_m(-f_m)\cdots\mathsf E_1(-f_1)
    \diag(k^{-1},\ell^{-1})V_\eta^{-1}.
\]

\begin{drintrothm}\label{thm:B}
There is a bijection between ordered sequences $(f_1,\ldots,f_m)$ of nonzero odd twisted polynomials in $L\{\tau\}$ satisfying
\[
    \sum_{i=1}^m\deg_\tau f_i=r
\]
and rank-$r$ Drinfeld $\A$-modules over $L$ on the branch $\eta$ in a fixed coordinate.
For a given sequence, the scalars $k$ and $\ell$ are uniquely determined by
\[
    \ell=\frac{\eta-\eta^q}{\LC(f_1\cdots f_m)},\qquad
    k=\ell\,\frac{\theta-\eta}{\theta-\eta^q}.
\]
The corresponding Drinfeld module is given by
\[
    \phi_x=(H^{-1})_{21}P_\infty,\qquad
    \phi_y=(H^{-1})_{22}P_\infty.
\]
\end{drintrothm}

Write $\mathbf d=(d_1,\ldots,d_m)$, with $d_i=\deg_\tau f_i$, for the factorization type of $\phi$.
Every composition of $r$ into positive odd parts occurs.
For fixed $\mathbf d$, the coefficients of the odd powers of $\tau$ in the $f_i$ may be chosen freely, subject only to the nonvanishing of the leading coefficients.

\subsection{The strata on a fixed branch}

To describe the isomorphism classes of the modules in Theorem~\ref{thm:B}, we determine how scalar conjugation acts on the ordered factors.

For $\lambda\in L^\times$, scalar conjugation preserves the branch and acts by
\[
    \phi_a^\lambda=\lambda^{-1}\phi_a\lambda,\qquad
    f_i^\lambda=\lambda^{-1}f_i\lambda.
\]
Thus the factorization type $\mathbf d$ is an isomorphism invariant.

Let $\mathcal M_{r,\eta}$ denote the coarse moduli scheme of rank-$r$ Drinfeld $\A$-modules on the branch $\eta$ over reduced $K_\theta$-schemes, constructed in Proposition~\ref{prop:coarse-moduli-quotient}.
By Theorem~\ref{thm:all-rank-density}, $\mathcal M_{r,\eta}$ is geometrically irreducible of dimension $r-1$.
For each composition $\mathbf d$ of $r$ into positive odd integers, let $\mathcal Q_{\mathbf d}$ denote the locus of modules of type $\mathbf d$.

\begin{drintrothm}\label{thm:C}
The factorization strata $\mathcal Q_{\mathbf d}$ form a partition of $\mathcal M_{r,\eta}$ into locally closed reduced subschemes.
Each stratum is geometrically integral and normal.
Its dimension depends only on the number $m$ of factors and is given by ${\dim\mathcal Q_{\mathbf d}=(r+m)/2-1}$.

The structure of the stratum admits a particularly simple description when $\gcd(d_1,\ldots,d_m)=1$.
In this case, there is a noncanonical isomorphism
\[
    \mathcal Q_{\mathbf d}\simeq\mathbb G_m^{m-1}\times\mathbb A^{(r-m)/2}.
\]
The unique stratum of maximal dimension is $\mathcal Q_{(1,\ldots,1)}$ in which all factors are linear, and it is a dense open torus in $\mathcal M_{r,\eta}$.
\end{drintrothm}

On the open torus, each factor has the form $f_i=\gamma_i\tau$ with $\gamma_i\in L^\times$.
Since scalar conjugation multiplies all the $\gamma_i$ by the same scalar $\lambda^{q-1}$, we have
\[
    \mathcal Q_{(1,\ldots,1)}\simeq\Spec K_\theta[u_1^{\pm1},\ldots,u_{r-1}^{\pm1}],
    \qquad u_i=\frac{\gamma_i}{\gamma_r}\quad(1\leqslant i<r).
\]

For $r\geqslant3$, the reduced complement of this torus has exactly $r-2$ geometric irreducible components, all of codimension one.
By Theorem~\ref{thm:all-rank-density}, they are precisely the closures of the strata with one cubic factor and all other factors linear.

More generally, refinement of the factorization types determines all closure relations among the strata.
Over $L$, Theorem~\ref{thm:closure-order} gives
\[
    \overline{\mathcal Q_{\mathbf d}}
    =\bigcup_{\mathbf d\text{ refines }\mathbf e}\mathcal Q_{\mathbf e},
\]
where the closure is taken with its reduced structure and $\mathbf e$ ranges over the types obtained from $\mathbf d$ by merging consecutive parts in groups of odd size.

\subsection{Ordered factors and chains of vector bundles}


The ordered factors themselves can be recovered from the Frobenius action on a chain of vector bundles associated with the motive.
Let $(M_\phi,\Phi)$ be the motive of a rank-$r$ Drinfeld $\A$-module $\phi$ on the branch $\eta$, with distinguished generator $\s$.
On $C=\PP^1_L$, the successive Frobenius iterates of $\s$ define the chain
\[
    \mathcal E_n=\sum_{j=0}^{r-1+n}\OO_C\tau^j\s
    \qquad(n\geqslant0).
\]
The initial bundle $\mathcal E_0$ is trivial of rank $r$.
Each inclusion $\mathcal E_n\subseteq\mathcal E_{n+1}$ is an elementary modification at $[\eta^{q^n}]$, and the chain satisfies
\[
    \mathcal E_{n+2r}=\mathcal E_n([\eta]+[\eta^q]).
\]
The Frobenius of the motive induces injections $\Phi_n:\mathcal E_n^{(1)}\longrightarrow\mathcal E_{n+1}$ with cokernel of length one supported at $[\theta]$.

The first modification determines a line of sections vanishing at $[\infty]$,
\[
    H^0(C,\mathcal E_1(-[\infty]))=LP_\infty\s.
\]
Put $\s'=P_\infty\s$. The two sections $(t-\eta^q)\s'$ and $(t-\eta)\s'$ belong to $H^0(C,\mathcal E_1)$.
In the basis $\s,\tau\s,\ldots,\tau^r\s$, the coefficient of $\s$ is nonzero in both sections.
Normalizing this coefficient to one gives $h_0\s$ and $h_1\s$, respectively, with $h_0,h_1\in L\{\tau\}$.

\begin{drintrothm}\label{thm:D}
The ordered factors $f_1,\ldots,f_m$ of $\phi$ in Theorem~\ref{thm:B} are uniquely recovered from the two normalized sections $h_0\s$ and $h_1\s$ through the relations
\[
    h_{i-1}=f_i h_i+h_{i+1}
    \quad(1\leqslant i\leqslant m),\qquad h_m=h_{m+1}=1.
\]
Conversely, for any ordered sequence as in Theorem~\ref{thm:B}, the backward recursion from $h_m=h_{m+1}=1$ determines a unique periodic chain of vector bundles with Frobenius and distinguished generator, up to isomorphism, through the relation
\[
    \frac{t-\eta}{\theta-\eta}\,h_0\s
    =\frac{t-\eta^q}{\theta-\eta^q}\,h_1\s.
\]
\end{drintrothm}

Since $\deg_\tau h_0=r$ and $\deg_\tau h_1<r$, this relation determines $\tau^r\s$ in the cyclic basis of $\mathcal E_0$.
Restricting the chain to $U=C\setminus\{[\eta],[\eta^q]\}$ gives
\[
    M=\Gamma(U,\mathcal E_0)=L\{\tau\}\s.
\]
The identities $a\s=\phi_a\s$ for $a\in\A$ recover precisely the Drinfeld module of Theorem~\ref{thm:B}.

\subsection{Organization of the paper.}
Section~\ref{sec:from-Drinfeld} derives the motive relation from the ideal polynomials, and Section~\ref{sec:from-motives} proves Theorem~\ref{thm:A}.
Sections~\ref{sec:matrix-factorization} and~\ref{sec:moduli-scalar-conjugation} prove Theorems~\ref{thm:B} and~\ref{thm:C}, respectively.
Section~\ref{sec:low-rank-moduli-coordinates} derives explicit coefficient formulas and examines when coefficient invariants give coordinates on the strata in low ranks.
Section~\ref{sec:pole-filtrations} gives a geometric construction of the ordered factors, proves Theorem~\ref{thm:D}, and determines the closure relations among the factorization strata.

\section{From Drinfeld modules to motives}\label{sec:from-Drinfeld}

For a rank-$r$ Drinfeld $\A$-module $\phi$ on the branch $\eta$, the ideal relation $tI_\infty=I_0$ yields a companion relation for $\tau^r\s$.
Its coefficients have at most a simple pole at $[\eta]$.
This relation shows that $\s,\tau\s,\ldots,\tau^{r-1}\s$ form an $\A_L$-basis of $M_\phi$.

\subsection{Geometric and characteristic data}
Let $\K=\Fq(t)$ and let $P_\pi$ be the degree-two place represented by the monic irreducible polynomial
\[
    \pi(t)=(t-\zeta)(t-\zeta^q)
    =t^2-\mathrm{Tr}(\zeta)t+\zeta^{q+1}.
\]
Here $\zeta\in\mathbb F_{q^2}\setminus\Fq$, and $\mathrm{Tr}:\mathbb F_{q^2}\to\Fq$ is the trace.
Write $\infty$ for the usual point at infinity on $\PP^1_{\Fq}$.

Put $x=1/\pi(t)$ and $y=t/\pi(t)$.
They satisfy
\begin{equation}\label{eq:rho}
    \rho(x,y):=y^2-\mathrm{Tr}(\zeta)xy+\zeta^{q+1}x^2-x=0,
\end{equation}
and the coordinate ring of the $P_\pi$-punctured line is
\[
    \A:=H^0(\PP^1_{\Fq}-P_\pi,\OO_{\PP^1_{\Fq}})
    \cong \Fq[x]\oplus\Fq[x]y.
\]
Identify the residue field at $P_\pi$ with $\mathbb F_{q^2}$ by sending the residue class of $t$ to $\zeta$.

\begin{defn}\label{def:sign}
For the chosen residue-field identification, define
\[
    \Sgn(f)=\overline{\pi^{-v_{P_\pi}(f)}f}\in\mathbb F_{q^2}^{\times}
    \qquad(f\in\K^\times),
\]
where the bar denotes reduction at $P_\pi$.
In particular,
\[
    \Sgn(x)=1,\qquad \Sgn(y)=\zeta.
\]
\end{defn}

Let $\theta$ be transcendental over $\Fq$, and let $L$ be an algebraically closed field containing $K_{\theta}$.
Regard $t$ as an indeterminate over $L$.
Make $L$ an $\A$-field of generic characteristic by
\[
    \iota:\A\longrightarrow L,\qquad
    \iota(x)=\frac1{\pi(\theta)},\qquad
    \iota(y)=\frac{\theta}{\pi(\theta)}.
\]
Thus $\iota$ is induced by $t\mapsto\theta$, and $\ker\iota=0$.

We write $[\zeta]$ for the place of $L(t)$ at $t = \zeta$.
Over $L$ the point $P_\pi$ splits into $[\zeta]$ and $[\zeta^q]$. We therefore put
\[
    \A_L:=H^0(\PP^1_L-\{[\zeta],[\zeta^q]\},\OO_{\PP^1_L})
    \cong\A\otimes_{\Fq}L.
\]
We also write $\K_L=\operatorname{Frac}(\A_L)$.
Let $\iota_L:\A_L\to L$ be the $L$-algebra homomorphism extending $\iota$.
We denote its kernel, the maximal ideal $\mathfrak m_\theta$ at $\theta$, by
\begin{equation}
    \mathfrak j:=\ker\iota_L.
\end{equation}
This is Hartl's characteristic ideal \cite{Hartl17}*{p.~1430}.

\subsection{Drinfeld modules and effective motives}\label{subsec:drinfeld-and-motives}
The twisted polynomial ring $L\{\tau\}$ is defined by $\tau\ell=\ell^q\tau$ for $\ell\in L$.
For $P=\sum_i p_i\tau^i$, put $\partial P=p_0$ and write $\LC(P)$ for the leading coefficient when $P\ne0$.
We apply $\partial$ entrywise to matrices.
Every nonzero left ideal of $L\{\tau\}$ has a unique monic generator \cite{Papikian23}*{Corollary~3.1.15}.

\begin{defn}\label{def:drinfeld-module}
A rank-$r$ Drinfeld $\A$-module over $(L,\iota)$ is an $\Fq$-algebra homomorphism $\phi:\A\to L\{\tau\}$ such that
\[
    \partial\phi_a=\iota(a),\qquad
    \deg_\tau\phi_a=r\dim_{\Fq}(\A/(a))
    \qquad(0\ne a\in\A).
\]
In particular, $\deg_\tau\phi_x=\deg_\tau\phi_y=2r$.
\end{defn}

Comparing top coefficients in $\phi_x\phi_y=\phi_y\phi_x$ and in $\phi_y^2-\mathrm{Tr}(\zeta)\phi_x\phi_y +\zeta^{q+1}\phi_x^2-\phi_x=0$ gives, successively, $\chi_\phi^{q^{2r}}=\chi_\phi$ and $\pi(\chi_\phi)=0$, where
\begin{equation}\label{eq:type}
 \chi_\phi := \frac{\LC(\phi_y)}{\LC(\phi_x)}.
\end{equation}
\begin{defn}\label{def:branch}
The branch of $\phi$ is indexed by $\eta_\phi:=\chi_\phi^{q^r}\in\{\zeta,\zeta^q\}$.
Since $\chi_\phi^{q^{2r}}=\chi_\phi$, the module $\phi$ lies on the branch indexed by $\eta$ if and only if $\LC(\phi_y)=\eta^{q^r}\LC(\phi_x)$.
\end{defn}

Scalar conjugation preserves $\chi_\phi$, and hence $\eta_\phi$, since it multiplies the leading coefficients of $\phi_x$ and $\phi_y$ by the same scalar.

If $\phi$ is \emph{sign-normalized}, that is, $\LC(\phi_a)=\Sgn(a)$ for every $0\ne a\in\A$, then $\Sgn(x)=1$ and $\Sgn(y)=\zeta$ give $\chi_\phi=\zeta$ and $\eta_\phi=\zeta^{q^r}$.
The weaker normalization $\LC(\phi_x)=1$ used in the moduli problem imposes no restriction on the branch.

To define effective motives, we first recall the Frobenius twist.

\begin{defn}\label{def:frobenius-twist}
The Frobenius twist of $\A_L$ is
\[
    (-)^{(1)}:\A_L\longrightarrow\A_L,\qquad
    a\otimes\ell\longmapsto a\otimes\ell^q.
\]
For an $\A_L$-module $M$, put
\[
    M^{(1)}:=\A_L\otimes_{(-)^{(1)},\A_L}M.
\]
\end{defn}

\begin{defn}\label{def:effective-motive}
Following \cite{Hartl17}*{Definition~1.1}, an effective $\A$-motive of rank $r$ over $(L,\iota)$ is a pair $(M,\Phi)$, where $M$ is a finite projective $\A_L$-module of rank $r$ and $\Phi:M^{(1)}\to M$ is an $\A_L$-linear map whose cokernel is annihilated by $\mathfrak j^n$ for some $n\geqslant1$.
It has dimension $d$ if $\coker\Phi$ is a $d$-dimensional $L$-vector space annihilated by $\mathfrak j^d$.
\end{defn}

\subsection{The associated motive and ideal isogenies}
\begin{defn}\label{def:associated-module}
Let $\phi:\A\to L\{\tau\}$ be a Drinfeld $\A$-module of rank $r$
over $(L,\iota)$. The \emph{$\A$-motive associated with $\phi$}
is the pair $(M_\phi,\Phi)$ defined as follows.
The underlying $\A_L$-module is $M_\phi=L\{\tau\}$ with action
\[
    (a\otimes c)\cdot P=cP\phi_a
    \qquad(a\in\A,\ c\in L,\ P\in L\{\tau\}).
\]
The linearized Frobenius is the $\A_L$-linear map
\[
    \Phi:M_\phi^{(1)}\longrightarrow M_\phi,\qquad
    1\otimes P\longmapsto \tau P.
\]
\end{defn}

Since the $\phi_a$ commute, right multiplication by $\phi_a$ defines a left
$\A$-action. Left multiplication by $\tau$ is semilinear, since
$\tau(f\cdot P)=f^{(1)}\cdot(\tau P)$ for $f\in\A_L$. This makes $\Phi$
well defined.

Under the standard identification of twisted polynomials with $\Fq$-linear
endomorphisms of $\mathbb G_{a,L}=\Spec L[z]$, this agrees with Hartl's construction
\cite{Hartl17}*{Definition~3.4}.
By \cite{Hartl17}*{Proposition~2.3(c), Theorems~3.5 and~3.9},
$(M_\phi,\Phi)$ is an effective $\A$-motive of rank $r$ and dimension one.
In particular, $\Phi$ is injective and
\begin{equation}\label{eq:hartl-cokernel}
    \dim_L\coker\Phi=1,\qquad \mathfrak j\coker\Phi=0.
\end{equation}
Since $\A_L$ is a principal ideal domain, the finite projective
$\A_L$-module $M_\phi$ is free of rank $r$.

For the converse construction, we keep track of the element $\s:=1\in M_\phi$.
Under left multiplication, $M_\phi=L\{\tau\}\s$ is free of rank one
over $L\{\tau\}$. For $a\in\A$ and $P\in L\{\tau\}$ we have
\[
    a\cdot(P\s)=P\phi_a\s,\qquad
    a\cdot\s=\phi_a\s.
\]
In particular, $\phi_a$ is the unique $P\in L\{\tau\}$ such that $a\cdot\s=P\s$.

\begin{remark}\label{rem:scalar-conjugation}
Every free left $L\{\tau\}$-generator of $M_\phi$ has the form $\s_\lambda=\lambda^{-1}\s$ for a unique $\lambda\in L^\times$, since $L\{\tau\}^{\times}=L^\times$.
The generator $\s_\lambda$ corresponds to the coordinate $z_\lambda=\lambda^{-1}z$.
With respect to $\s_\lambda$, the $\A$-action is described by $\phi^\lambda$, defined by
\begin{equation}\label{eq:scalar-conjugation-convention}
    \phi_a^\lambda:=\lambda^{-1}\phi_a\lambda
    \qquad(a\in\A).
\end{equation}
Indeed,
\[
a\cdot\s_\lambda =\lambda^{-1}\phi_a\s =(\lambda^{-1}\phi_a\lambda)\s_\lambda.
\]
Only the generator has changed.
\end{remark}

To relate the ideals $I_\infty$ and $I_0$ to the motive $M_\phi$, we recall the basic properties of ideal isogenies.
See \cite{Papikian23} for the general theory.
\begin{lem}\label{lem:ideal-isogeny}
For a nonzero integral ideal $I\subset\A$, put $\deg I=\dim_{\Fq}(\A/I)$, and let $\phi_I$ be the monic generator of $\sum_{a\in I}L\{\tau\}\phi_a$.
Then
\begin{equation}
    IM_\phi=L\{\tau\}\phi_I\s,
    \qquad \deg_\tau\phi_I=r\deg I,
    \qquad \partial\phi_I\ne0.
\end{equation}
There is a unique Drinfeld $\A$-module $I*\phi$ of the same rank and characteristic such that
\begin{equation}\label{eq:ideal-isogeny-phi}
    \phi_I\phi_a=(I*\phi)_a\phi_I
    \qquad(a\in\A).
\end{equation}
\end{lem}
\begin{proof}
Write $D=L\{\tau\}$. The action of $\A$ by right composition gives
$IM_\phi=\sum_{a\in I}D\phi_a\s=D\phi_I\s$.
Right division by $\phi_I$ and freeness over $\A_L$ give
\[
 \deg_\tau\phi_I=\dim_L(M_\phi/IM_\phi)
 =r\dim_L(\A_L/I\A_L)=r\deg I.
\]
For $0\ne a\in I$, the identity $\phi_a=u\phi_I$ for some $u\in D$ gives
$\partial u\,\partial\phi_I=\iota(a)\ne0$.
For each $b\in\A$, stability of $IM_\phi$ under $b$ gives
$\phi_I\phi_b=\psi_b\phi_I$ for a unique $\psi_b\in D$.
Right cancellation of $\phi_I$ proves that $b\mapsto\psi_b$ is a unital $\Fq$-algebra homomorphism.
Comparing constant terms and, for $b\ne0$, degrees shows that $\partial\psi_b=\iota(b)$ and $\deg_\tau\psi_b=\deg_\tau\phi_b$. Thus $\psi=I*\phi$.
\end{proof}

\begin{lem}\label{lem:ideal-composition}
For nonzero integral ideals $I,J$ and nonzero $a\in\A$, one has
\begin{equation}
    \phi_{IJ}=(I*\phi)_J\phi_I,
    \qquad
    \phi_{(a)}=\LC(\phi_a)^{-1}\phi_a.
\end{equation}
\end{lem}
\begin{proof}
Put $D=L\{\tau\}$ and $\psi=I*\phi$. By the preceding lemma,
\[
 (IJ)M_\phi=J(IM_\phi)
 =\sum_{b\in J}D\phi_I\phi_b\s
 =\sum_{b\in J}D\psi_b\phi_I\s
 =D\psi_J\phi_I\s.
\]
Both $\psi_J\phi_I$ and $\phi_{IJ}$ are monic, so they coincide.
For a principal ideal, $aM_\phi=D\phi_a\s$ gives the second formula by monic normalization.
\end{proof}

Let $I_\infty=(x,y)$ and $I_0=(\zeta^{q+1}x-1,y)$.
Both ideals have degree one and satisfy
\[
    I_\infty^2=(x),\qquad I_0I_\infty=(y),
    \qquad tI_\infty=I_0.
\]
\begin{prop}\label{prop:ideal-factorization}
Put $\widetilde\phi=I_\infty*\phi$. Then
\begin{align}
    \phi_x&=\LC(\phi_x)\widetilde\phi_{I_\infty}\phi_{I_\infty},
    &\phi_y&=\LC(\phi_y)\widetilde\phi_{I_0}\phi_{I_\infty},
    \label{eq:ideal-factorization}\\
    \widetilde\phi_x&=\phi_{I_\infty}\LC(\phi_x)\widetilde\phi_{I_\infty},
    &\widetilde\phi_y&=\phi_{I_\infty}\LC(\phi_y)\widetilde\phi_{I_0}.
    \nonumber
\end{align}
\end{prop}
\begin{proof}
Apply Lemma~\ref{lem:ideal-composition} to the ideal identities above, and then substitute the resulting formulas into \eqref{eq:ideal-isogeny-phi}.
\end{proof}

\subsection{The companion relation and the cyclic basis}\label{subsec:linearized-frobenius}
The identity $tI_\infty=I_0$ suggests a relation between the two ideal polynomials.
Since $t\notin\A$, we first consider multiplication by $t$ on the rational motive
\[
    M_{\phi,\mathrm{rat}}=\K_L\otimes_{\A_L}M_\phi.
\]
Since $M_\phi$ is projective, it embeds into $M_{\phi,\mathrm{rat}}$.
The $\tau$-action extends by
\[
    \tau(g\otimes m)=g^{(1)}\otimes\tau m,
\]
where the twist $(-)^{(1)}$ fixes $t$ and raises coefficients in $L$ to their $q$-th powers.

Multiplication by $t$ need not preserve $M_\phi$.
The following lemma determines precisely which elements of $M_\phi$ it sends back into $M_\phi$.

\begin{lem}\label{lem:t-domain}
Inside $M_{\phi,\mathrm{rat}}$, one has
\[
    \{m\in M_\phi:t\cdot m\in M_\phi\}=I_\infty M_\phi.
\]
Consequently, multiplication by $t$ maps $I_\infty M_\phi$ into $M_\phi$, with image
\[
    t\cdot(I_\infty M_\phi)=I_0M_\phi.
\]
\end{lem}
\begin{proof}
Put $z=t^2/\pi(t)$.
The quadratic relation \eqref{eq:rho} gives
\begin{equation}\label{eq:z-relation}
    z-\mathrm{Tr}(\zeta)y+\zeta^{q+1}x=1.
\end{equation}
First, every $m\in I_\infty M_\phi$ can be written as $m=xm_0+ym_1$ with $m_0,m_1\in M_\phi$.
Hence
\[
    tm=y m_0+z m_1\in M_\phi,
\]
which proves the inclusion $I_\infty M_\phi\subset\{m\in M_\phi:tm\in M_\phi\}$.

Conversely, suppose that $m,tm\in M_\phi$.
Using $tx=y$, $ty=z$ and \eqref{eq:z-relation}, we obtain
\[
    m=x\cdot(\zeta^{q+1}m)+y\cdot(tm-\mathrm{Tr}(\zeta)m).
\]
Both $\zeta^{q+1}m$ and $tm-\mathrm{Tr}(\zeta)m$ belong to $M_\phi$, so $m\in I_\infty M_\phi$.
This proves the reverse inclusion.

Finally, $tI_\infty=I_0$ gives $t\cdot(I_\infty M_\phi)=I_0M_\phi$.
\end{proof}

\begin{cor}\label{cor:ideal-polynomial-relation}
Put $\eta=\eta_\phi$.
Then
\begin{equation}\label{eq:tphi_Iinfty}
    t\cdot(\phi_{I_\infty}\s)=\eta\phi_{I_0}\s.
\end{equation}
Moreover, $\delta:=\partial\phi_{I_\infty}\ne0$ and
\begin{equation}\label{eq:constant-terms}
    \eta\partial\phi_{I_0}=\theta\delta.
\end{equation}
\end{cor}
\begin{proof}
Lemma~\ref{lem:t-domain} shows that $t\cdot(\phi_{I_\infty}\s)\in M_\phi$.
Since $tI_\infty=I_0$ and $t$ commutes with the left $L\{\tau\}$-action, $t\cdot(\phi_{I_\infty}\s)$ generates $I_0M_\phi$ over $L\{\tau\}$.
The uniqueness of monic ideal generators gives
\[
    t\cdot(\phi_{I_\infty}\s)=c\phi_{I_0}\s
\]
for some $c\in L^\times$.
Using $\phi_y\s=t\cdot(\phi_x\s)$ and \eqref{eq:ideal-factorization}, comparison of the coefficients of $\tau^{2r}$ gives
\[
    \LC(\phi_y)=\LC(\phi_x)c^{q^r}.
\]
Thus $c^{q^r}=\chi_\phi$.
By Definition~\ref{def:branch}, injectivity of Frobenius yields $c=\eta$.
Finally, multiplying \eqref{eq:tphi_Iinfty} by $x$ gives
\[
    (\eta\phi_{I_0})\phi_x=\phi_{I_\infty}\phi_y.
\]
Comparing constant terms proves \eqref{eq:constant-terms}.
\end{proof}

Since both ideal polynomials are monic of degree $r$, their difference has degree less than $r$.
We may therefore write
\[
 \phi_{I_\infty}=\tau^r+\sum_{i=0}^{r-1}A_i\tau^i,\qquad
 B_\eta:=\eta(\phi_{I_0}-\phi_{I_\infty})=\sum_{i=0}^{r-1}a_i\tau^i.
\]
By \eqref{eq:constant-terms}, $A_0=\delta$ and $a_0=(\theta-\eta)\delta$.
By the definition of $B_\eta$, \eqref{eq:tphi_Iinfty} becomes
\[ (t-\eta)\phi_{I_\infty}\s=B_\eta\s. \]
Expanding it in $M_{\phi,\mathrm{rat}}$ gives
\begin{equation}\label{eq:motive-relation}
 \tau^r\s=\sum_{i=0}^{r-1}c_i\tau^i\s,\qquad
 c_i=\frac{a_i}{t-\eta}-A_i,\qquad c_0=\delta\frac{\theta-t}{t-\eta}.
\end{equation}
Since $(t-\eta)^{-1}=y-\eta^q x\in\A_L$, the above relation holds in $M_\phi$.

\begin{prop}\label{prop:cyclic-basis}
The elements $\s,\tau\s,\ldots,\tau^{r-1}\s$ form an $\A_L$-basis of $M_\phi$, so
\[
    M_\phi=\bigoplus_{i=0}^{r-1}\A_L\tau^i\s.
\]
\end{prop}
\begin{proof}
Let $M_0 =\sum_{i<r}\A_L\tau^i\s$.
The semilinearity of $\tau$ and \eqref{eq:motive-relation} show that $\tau M_0 \subset M_0$.
Consequently every $\tau^j\s$ belongs to $M_0$.
Since $L\subset\A_L$ and $M_\phi=L\{\tau\}\s$, this proves $M_0 = M_\phi$.

By the discussion after \eqref{eq:hartl-cokernel}, $M_\phi$ is free of rank $r$ over $\A_L$.
In particular, $\s,\tau\s,\ldots,\tau^{r-1}\s$ are $\A_L$-linearly independent and form a basis.
\end{proof}

In the cyclic basis of Proposition~\ref{prop:cyclic-basis}, the relation \eqref{eq:motive-relation} gives the companion matrix of the linearized Frobenius $\Phi$.
Taking the Frobenius twist of this basis in the source, we obtain
\[
    F_\eta(t)=
    \begin{pmatrix}
        0&0&\cdots&0&c_0\\
        1&0&\cdots&0&c_1\\
        0&1&\cdots&0&c_2\\
        \vdots&\vdots&\ddots&\vdots&\vdots\\
        0&0&\cdots&1&c_{r-1}
    \end{pmatrix},
    \qquad F_\eta=(c_0)\ \text{if }r=1.
\]
Here we indicate the branch by the subscript $\eta$.

\begin{prop}\label{prop:frobenius-cokernel}
The map $\Phi$ is injective.
Moreover,
\begin{equation}\label{eq:det-F}
    \det F_\eta=(-1)^{r-1}\delta\frac{\theta-t}{t-\eta},
\end{equation}
and
\[
    \coker\Phi\cong\A_L/(c_0)=\A_L/\mathfrak j\cong L.
\]
\end{prop}
\begin{proof}
The determinant \eqref{eq:det-F} follows directly from $F_\eta$.
Injectivity and the one-dimensional, $\mathfrak j$-annihilated cokernel are the general Hartl properties recorded in \eqref{eq:hartl-cokernel}.
It remains to identify the explicit quotient.

The first $r-1$ columns of $F_\eta$ give $\tau\s,\ldots,\tau^{r-1}\s$ in the image.
Subtracting their multiples from the last column gives $c_0\s$.
Hence
\[
    \Phi(M_\phi^{(1)})
    =\A_Lc_0\s\oplus\bigoplus_{i=1}^{r-1}\A_L\tau^i\s,
    \qquad
    \coker\Phi\cong\A_L/(c_0).
\]
Then $\mathfrak j\coker\Phi=0$ implies $\mathfrak j\subset(c_0)$.
Since $\coker\Phi$ is one-dimensional over $L$, the ideal $(c_0)$ is nonzero and proper.
As $\mathfrak j=\ker\iota_L$ is the maximal ideal $\mathfrak m_\theta$, the inclusions $\mathfrak j\subset(c_0)\subsetneq\A_L$ force $(c_0)=\mathfrak j$.
Finally, $\iota_L$ induces the isomorphism $\A_L/\mathfrak j\cong L$.
\end{proof}

In the converse construction, the condition $(c_0)=\mathfrak j$ ensures the prescribed characteristic.
The remaining question is whether $M=L\{\tau\}\s$.

\section{From motives to Drinfeld modules}\label{sec:from-motives}

Fix $r\geqslant1$ and $\eta\in\{\zeta,\zeta^q\}$.
We construct the motive of Theorem~\ref{thm:A} from the coefficients of $P_\infty$ and $\eta(P_0-P_\infty)$.
We then prove that $M=L\{\tau\}\s$ if and only if $H$ is invertible over $L\{\tau\}$.


\subsection{The effective motive and the generation condition}
For the converse construction, we use the shtuka function
\begin{equation}
    f_\eta(t):=
    \frac{\theta-t}{(\theta-\eta)(t-\eta)}
    =\frac1{t-\eta}-\frac1{\theta-\eta}.
\end{equation}
Its divisor on $\PP^1_L$ is $[\theta]-[\eta]$, and $f_\eta\in\A_L$.

Choose $A_0=\delta\in L^\times$, set $a_0=(\theta-\eta)\delta$, and take arbitrary $A_i,a_i\in L$ for $1\leqslant i<r$.
Put
\begin{equation}\label{eq:coefficient-data}
 c_i=\frac{a_i}{t-\eta}-A_i=c_i(\theta)+a_i f_\eta(t)
 \quad(0\leqslant i<r),\qquad c_0=a_0 f_\eta(t).
\end{equation}
Thus $f_\eta$ spans the kernel of evaluation at $\theta$ on $L+L\cdot(t-\eta)^{-1}$.

Let $M$ be a free $\A_L$-module with ordered basis $\{ e_0,\ldots,e_{r-1}\}$.
Define an operator $\tau$ on $M$ by
\[
\tau\left(\sum_{i=0}^{r-1}b_i e_i\right) = \sum_{i=0}^{r-2}b_i^{(1)}e_{i+1} +b_{r-1}^{(1)}\sum_{i=0}^{r-1}c_i(t)e_i, \qquad b_i\in \A_L.
\]
It satisfies
\[ \tau(bm)=b^{(1)}\tau(m),\qquad b \in \A_L, \, m \in M. \]
In particular, $\tau(\ell m)=\ell^q\tau(m)$ for $\ell\in L$.
Thus it defines a left $L\{\tau\}$-module structure on $M$.

Put $\s=e_0$. Then $e_i=\tau^i \s$ for $0\leqslant i<r$.
In particular,
\begin{equation}\label{eq:Mlattice}
 M=\bigoplus_{i=0}^{r-1}\A_L\,\tau^i\s.
\end{equation}
The last basis relation becomes
\begin{equation}\label{eq:reverse-motive-relation}
 \tau^r\s=\sum_{i=0}^{r-1}c_i\tau^i\s.
\end{equation}

Linearizing $\tau$ gives the $\A_L$-linear map
\[
\Phi:M^{(1)}\longrightarrow M, \qquad a\otimes m\longmapsto a \tau m.
\]

\begin{lem}\label{lem:lattice-effective}
The pair $(M,\Phi)$ is an effective $\A$-motive of rank $r$ and dimension one.
More precisely, $\Phi$ is injective and
\[
    \coker\Phi \cong\A_L/\mathfrak j \cong L,
\]
and the resulting isomorphism $\coker\Phi\cong L$ sends the class of $\s$ to $1$.
\end{lem}
\begin{proof}
In the bases $(1\otimes\tau^i\s)$ and $(\tau^i\s)$, the matrix of $\Phi$ is
\[
    F_\eta=\begin{pmatrix}
        0&\cdots&0&c_0\\
        1&\ddots&0&c_1\\
        \vdots&\ddots&0&\vdots\\
        0&\cdots&1&c_{r-1}
    \end{pmatrix},
    \qquad F_\eta=(c_0)\ \text{if }r=1.
\]
Its determinant is $(-1)^{r-1}c_0\ne0$, so $\Phi$ is injective.
Its columns give
\[
    \Phi(M^{(1)})
    =\A_Lc_0\s\oplus\bigoplus_{i=1}^{r-1}\A_L\tau^i\s,
    \qquad
    \coker\Phi\cong\A_L/(c_0).
\]

Since $c_0=a_0f_\eta$ and $a_0\in L^\times$, it remains to identify $(f_\eta)$.
The divisor formula $\operatorname{div}(f_\eta)=[\theta]-[\eta]$ shows that $ (f_\eta)=\mathfrak m_\theta=\mathfrak j$ and $ \A_L/(f_\eta)\cong\A_L/\mathfrak j\cong L$.
Therefore, $\coker\Phi$ is one-dimensional over $L$ and annihilated by $\mathfrak j$.
\end{proof}

Since $\A_L=L[x,y]$, the generation condition $M = L\{\tau\}\s$ can be reduced to verifying that $x\s$ and $y\s$ belong to $L\{\tau\}\s$.

\begin{prop}\label{prop:generation-criterion}
For the motive $(M,\Phi)$ in \eqref{eq:Mlattice}, the following conditions are equivalent.
\begin{enumerate}[label=\textup{(\arabic*)},leftmargin=2.5em]
    \item $x\s,y\s\in L\{\tau\}\s$,
    \item $L\{\tau\}\s$ is stable under the $\A_L$-action,
    \item $M=L\{\tau\}\s$,
    \item the map $\Psi:L\{\tau\}\to M$, $P\mapsto P\s$, is an isomorphism of left $L\{\tau\}$-modules.
\end{enumerate}
\end{prop}
\begin{proof}
Put $M_0=L\{\tau\}\s$.
Since $x^{(1)}=x$ and $y^{(1)}=y$, multiplication by $x$ or $y$ commutes with the left $L\{\tau\}$-action.
Thus (1) implies $x(P\s)=P(x\s)\in M_0$ and $y(P\s)=P(y\s)\in M_0 $ for every $P\in L\{\tau\}$.
Since $M_0$ is $L$-stable and $\A_L=L[x,y]$, this proves (2).

If (2) holds, then $\A_L\tau^i\s\subset M_0$ for $0\leqslant i<r$.
Since $\{ \tau^i\s \}$ forms an $\A_L$-basis of $M$ and $M_0\subset M$, we obtain $M=M_0$, proving (3).
The implication (3)$\Rightarrow$(1) is immediate.

Under (3), $\Psi$ is surjective.
We now show that, in the present setting, surjectivity automatically implies injectivity.
Suppose $0\ne P \in\ker\Psi$ has degree $d$.
Then $\ker\Psi$ contains $L\{\tau\} P$, so $\Psi$ factors through $L\{\tau\}/L\{\tau\} P$, which has $L$-dimension $d$ by right division by $P$.
This would make $M$ finite-dimensional over $L$.
But $\A_L\s\cong\A_L$ is a direct summand of $M$, and the elements $x^n\s$ are $L$-linearly independent.
This contradiction gives $\ker\Psi=0$, proving (4).
Finally, (4) implies (3) by surjectivity.
\end{proof}

Even in rank two, $\Psi$ can be injective while $L\{\tau\}\s$ is a proper submodule of $M$.

\begin{example}\label{ex:proper-tau-submodule}
Take $r=2$, $c_1=0$, and $c_0=a_0f_\eta$ with $a_0\ne0$.
Lemma~\ref{lem:lattice-effective} still applies.
For $n\geqslant0$,
\[
    \tau^{2n}\s=\left(\prod_{j=0}^{n-1}c_0^{(2j)}\right)\s,
    \qquad
    \tau^{2n+1}\s=\left(\prod_{j=0}^{n-1}c_0^{(2j+1)}\right)\tau\s.
\]
{
The even coefficients have poles only at $[\eta]$, of order $n$, while the odd coefficients have poles only at $[\eta^q]$, of order $n$.
Distinct pole orders give linear independence over $L$, so $L\{\tau\}\to L\{\tau\}\s$ is injective.
Nevertheless, $x\s\notin L\{\tau\}\s$: its $\s$-coordinate has a pole at $[\eta^q]$, whereas every $\s$-coordinate in the cyclic submodule is regular there.
Thus $L\{\tau\}\s$ is free but proper in $M$.
}

\end{example}

\subsection{Two \texorpdfstring{$\tau$}{tau}-polynomials and the quadratic ideal comparison}
The two elements $x\s$ and $y\s$ in Proposition~\ref{prop:generation-criterion} both belong to $I_\infty M$.
For a Drinfeld $\A$-module $\phi$ on the branch $\eta$, Lemma~\ref{lem:ideal-isogeny} and Corollary~\ref{cor:ideal-polynomial-relation} give
\[
    I_\infty M_\phi=L\{\tau\}\phi_{I_\infty}\s,
    \qquad t(\phi_{I_\infty}\s)=\eta\phi_{I_0}\s.
\]
Guided by these identities, we define the candidate ideal polynomials $P_\infty$ and $P_0$ by setting
\begin{equation}\label{eq:first-block-candidates}
 P_\infty=\tau^r+\sum_{i=0}^{r-1}A_i\tau^i,\qquad
 B_\eta=\sum_{i=0}^{r-1}a_i\tau^i,\qquad
 P_0=P_\infty+\eta^{-1}B_\eta.
\end{equation}
The polynomials $P_\infty$ and $P_0$ are monic of degree $r$.
The decomposition in \eqref{eq:coefficient-data} now reads
\[
 \tau^r\s=\sum_{i=0}^{r-1}c_i(\theta)\tau^i\s+f_\eta(t)B_\eta\s.
\]
By \eqref{eq:reverse-motive-relation}, $P_\infty\s=(t-\eta)^{-1}B_\eta\s$ in $M_{\mathrm{rat}}=\K_L\otimes_{\A_L}M$, so
\begin{equation}\label{eq:candidate-block-relation}
    t(P_\infty\s)=\eta P_0\s.
\end{equation}

\begin{remark}\label{rem:s-prime}
Put $I=I_\infty\A_L=(x,y)$.
The calculation in Lemma~\ref{lem:t-domain} uses only freeness over $\A_L$. Applied to $M$, it gives
\[
    \{m\in M:tm\in M\}=IM,
    \qquad t(IM)=I_0M.
\]
Since the right-hand side of \eqref{eq:candidate-block-relation} belongs to $M$, this gives
\begin{equation}\label{eq:s-prime}
    \s':=P_\infty\s\in IM, \qquad t\s'=\eta P_0\s\in M.
\end{equation}
\end{remark}

To study the pair $(x\s,y\s)\in(IM)^{\oplus2}$, we use the quadratic relation \eqref{eq:rho} to compare $M^{\oplus2}$ with $(IM)^{\oplus2}$.
In row-vector notation, set
\begin{equation}\label{eq:quadratic-ideal-matrices}
    G_\rho^{-1}=\begin{pmatrix}
        y-\mathrm{Tr}(\zeta)x&-\zeta^{q+1}x\\
        x&y
    \end{pmatrix},
    \qquad
    G_\rho=\begin{pmatrix}
        y/x&\zeta^{q+1}\\
        -1&y/x-\mathrm{Tr}(\zeta)
    \end{pmatrix}.
\end{equation}

The relevance of $G_\rho^{-1}$ to the generation condition follows from the identity
\[
    (0,\s)G_\rho^{-1}=(x\s,y\s).
\]

\begin{lem}\label{lem:quadratic-ideal-comparison}
The matrices \eqref{eq:quadratic-ideal-matrices} induce mutually inverse isomorphisms
\[
    \A_L^{\oplus2}\xrightarrow{\ G_\rho^{-1}\ }I\oplus I,
    \qquad
    I\oplus I\xrightarrow{\ G_\rho\ }\A_L^{\oplus2}.
\]
Tensoring with the free $\A_L$-module $M$ \eqref{eq:Mlattice} gives mutually inverse isomorphisms
\[
    M^{\oplus2}\cong(IM)^{\oplus2}.
\]
These isomorphisms are left $L\{\tau\}$-linear, with $\tau$ acting componentwise on both direct sums.
\end{lem}
\begin{proof}
All entries of $G_\rho^{-1}$ belong to $I$.
Since
\[
    (y/x)x=y,
    \qquad
    (y/x)y=1+\mathrm{Tr}(\zeta)y-\zeta^{q+1}x,
\]
multiplication by $y/x$ maps $I$ into $\A_L$, so $G_\rho$ is defined on $I\oplus I$.
Direct multiplication and \eqref{eq:rho} give
\[
    G_\rho^{-1} G_\rho=G_\rho G_\rho^{-1}
    =\left(\frac{y^2}x-\mathrm{Tr}(\zeta)y+\zeta^{q+1}x\right)I_2
    =I_2.
\]
Local freeness identifies $I\otimes_{\A_L}M$ with $IM$.
Finally, all matrix entries lie in $\Fq(t)$ and hence are fixed by $(-)^{(1)}$, so the maps commute with $\tau$.

\end{proof}

The entries of $G_\rho$ involve $t=y/x$.
To use the comparison on $\s'=P_\infty\s$, we can replace $t\s'$ by $\eta P_0\s$ according to \eqref{eq:s-prime}.
This leads to the twisted polynomial matrix
\begin{equation}\label{eq:candidate-tau-matrix}
    H := \begin{pmatrix}
        \eta P_0&\zeta^{q+1}P_\infty\\
        -P_\infty&\eta P_0-\mathrm{Tr}(\zeta)P_\infty
    \end{pmatrix}.
\end{equation}

\subsection{Reconstruction and the ideal polynomials}
Throughout this subsection, assume that $M=L\{\tau\}\s$.
We first reconstruct the Drinfeld $\A$-module $\phi$ from the action of $\A$ on $M$.

\begin{prop}\label{prop:drinfeld-reconstruction}
Assume the equivalent conditions of Proposition~\ref{prop:generation-criterion}.
For each $a\in\A$, define $\phi_a\in L\{\tau\}$ uniquely by
\[
    a\s=\phi_a\s.
\]
Then $\phi:\A\to L\{\tau\}$ is a Drinfeld module of rank $r$ and characteristic $\iota$, and its associated motive with generator $\s$ is $(M,\Phi)$.
\end{prop}
\begin{proof}
Existence and uniqueness follow from Proposition~\ref{prop:generation-criterion}(4).
Since the $\A$-action commutes with the left $L\{\tau\}$-action, we have
\[
    a(P\s)=P\phi_a\s.
\]
Consequently,
\[
    \phi_{ab}\s=(ab)\s=a(\phi_b\s)=\phi_b\phi_a\s,
    \qquad
    \phi_{ab}\s=(ba)\s=\phi_a\phi_b\s.
\]
Freeness on $\s$ gives $\phi_{ab}=\phi_a\phi_b$ and commutativity.
Additivity, $\phi_1=1$, and $\phi_\lambda=\lambda$ for $\lambda\in\Fq$ follow similarly.
Thus $\phi$ is an $\Fq$-algebra homomorphism.

We now verify the constant-term condition.
Freeness over $L\{\tau\}$ gives
\[
    M=\bigoplus_{j\geqslant0}L\tau^j\s.
\]
Put $N=\bigoplus_{j\geqslant1}L\tau^j\s$.
Every $\tau^j\s$ with $j\geqslant1$ equals $\Phi(1\otimes\tau^{j-1}\s)$, so $N\subset\Phi(M^{(1)})$.
Conversely, write $f\in\A_L$ as a finite sum $f=\sum_\nu\ell_\nu a_\nu$ with $\ell_\nu\in L$ and $a_\nu\in\A$.
Then
\[
    \Phi(f\otimes m)
    =\sum_\nu\ell_\nu\tau(a_\nu m)\in N,
\]
because applying $\tau$ raises every exponent in the expansion of $a_\nu m$.
Hence $\Phi(M^{(1)})=N$.
Reducing $a\s=\phi_a\s$ modulo $N$ gives
\[
    a\bar\s=\partial\phi_a\,\bar\s.
\]
By Lemma~\ref{lem:lattice-effective}, the isomorphism $\coker\Phi\cong\A_L/\mathfrak j$ sends $\bar\s$ to $1$, so $a\bar\s=\iota(a)\bar\s$ and $\bar\s\ne0$.
Therefore
\[
    \partial\phi_a=\iota(a).
\]

It remains to verify the degree condition. Let $0\ne a\in\A$.
Since $M$ is free over the domain $\A_L$, $a\s\ne0$, and hence $\phi_a\ne0$.
The identity $a(P\s)=P\phi_a\s$ gives
\[
    M/aM\cong L\{\tau\}/L\{\tau\}\phi_a.
\]
Right division by $\phi_a$ shows that the right-hand side has $L$-dimension $\deg_\tau\phi_a$.
On the other hand, freeness of rank $r$ over $\A_L$ gives
\[
    \dim_L(M/aM)
    =r\dim_L(\A_L/a\A_L)
    =r\dim_{\Fq}(\A/(a)).
\]
Thus $\deg_\tau\phi_a=r\dim_{\Fq}(\A/(a))$, completing the verification that $\phi$ is a rank-$r$ Drinfeld module.
The identity $a(P\s)=P\phi_a\s$ also shows that its associated motive has exactly the original $\A_L$- and $\tau$-actions.
\end{proof}

It remains to show that the polynomials $P_\infty$ and $P_0$ defined in \eqref{eq:first-block-candidates} are precisely the ideal polynomials of $\phi$ associated with $I_\infty$ and $I_0$, respectively.


\begin{lem}\label{lem:identify-first-blocks}
Assume the equivalent conditions of Proposition~\ref{prop:generation-criterion}, and let $\phi$ be the Drinfeld module obtained from Proposition~\ref{prop:drinfeld-reconstruction}.
We have
\[
    P_\infty=\phi_{I_\infty},
    \qquad P_0=\phi_{I_0},
    \qquad IM=L\{\tau\}\s'.
\]
Moreover, $\s'$ is free over $L\{\tau\}$, and $\LC(\phi_y)/\LC(\phi_x)=\eta^{q^r}$.
\end{lem}
\begin{proof}
Proposition~\ref{prop:generation-criterion} and Lemma~\ref{lem:ideal-isogeny} give $IM=L\{\tau\}\phi_{I_\infty}\s $ and $\deg_\tau\phi_{I_\infty}=r$.
By \eqref{eq:s-prime}, $\s'=P_\infty\s\in IM$.
There is $u\in L\{\tau\}$ with $P_\infty=u \phi_{I_\infty}$.
Both polynomials are monic of degree $r$, so $u=1$.
Thus $P_\infty=\phi_{I_\infty}$ and $IM=L\{\tau\}\s'$.
Since $L\{\tau\}$ has no zero divisors, $P_\infty\ne0$ and freeness on $\s$ imply freeness on $\s'$ in $IM$.

Next, multiplication by $t$ commutes with $L\{\tau\}$ and sends $IM$ onto $I_0M$.
Using \eqref{eq:candidate-block-relation},
\[
    L\{\tau\}\phi_{I_0}\s
    =I_0M
    =L\{\tau\}t\s'
    =L\{\tau\}P_0\s.
\]
Hence $P_0=v \phi_{I_0}$ for some $v \in L\{\tau\}$.
Again both polynomials are monic of degree $r$, so $v=1$.
Comparing \eqref{eq:candidate-block-relation} with Corollary~\ref{cor:ideal-polynomial-relation} gives $\eta=\eta_\phi$, hence the asserted leading-coefficient ratio.
\end{proof}

\subsection{The matrix criterion}
The matrix $H$ in \eqref{eq:candidate-tau-matrix} was constructed without assuming that $\s$ generates $M$ over $L\{\tau\}$.
We now show that the generation hypothesis of the preceding subsection is equivalent to the invertibility of $H$ over $L\{\tau\}$.
When this condition holds, the last row of $H^{-1}$, together with $P_\infty$, determines $\phi_x$ and $\phi_y$.

\begin{prop}\label{prop:matrix-generation-criterion}
The following two conditions are equivalent.
\begin{enumerate}[label=\textup{(\arabic*)},leftmargin=2.5em]
    \item $x\s,y\s\in L\{\tau\}\s$,
    \item $H$ has a two-sided inverse in $\operatorname{Mat}_2(L\{\tau\})$.
\end{enumerate}
When they hold, let $(Q_x,Q_y)$ be the last row of $H^{-1}$.
Then the reconstructed module satisfies
\[
    \phi_x=Q_xP_\infty,
    \qquad
    \phi_y=Q_yP_\infty,
    \qquad
    \widetilde\phi_x=P_\infty Q_x,
    \qquad
    \widetilde\phi_y=P_\infty Q_y,
\]
where $\widetilde\phi=I_\infty*\phi$.
\end{prop}
\begin{proof}
If (1) holds, Propositions~\ref{prop:generation-criterion} and \ref{prop:drinfeld-reconstruction} reconstruct $\phi$, and Lemma~\ref{lem:identify-first-blocks} gives
\[
    P_\infty=\phi_{I_\infty},
    \qquad P_0=\phi_{I_0},
    \qquad IM=L\{\tau\}\s'.
\]
Since $x\s,y\s\in IM$, there exist unique $Q_x,Q_y\in L\{\tau\}$ satisfying
\begin{equation}\label{eq:reverse-blocks}
    x\s=Q_x\s',
    \qquad y\s=Q_y\s'.
\end{equation}
Proposition~\ref{prop:ideal-factorization} gives
\[
    Q_x=\LC(\phi_x)\widetilde\phi_{I_\infty},
    \qquad
    Q_y=\LC(\phi_y)\widetilde\phi_{I_0}.
\]

By Proposition~\ref{prop:generation-criterion} and Lemma~\ref{lem:identify-first-blocks}, $(\s,0),(0,\s)$ and $(\s',0),(0,\s')$ are $L\{\tau\}$-bases of $M^{\oplus2}$ and $(IM)^{\oplus2}$, respectively.
For $G_\rho$, the identities $t=y/x$, $\s'=P_\infty\s$, and $t\s'=\eta P_0\s$ give
\[
\begin{aligned}
    (\s',0)G_\rho
    &=(t\s',\zeta^{q+1}\s')
     =(\eta P_0\s,\zeta^{q+1}P_\infty\s),\\
    (0,\s')G_\rho
    &=\left(-\s',(t-\mathrm{Tr}(\zeta))\s'\right)\\
    &=\left(-P_\infty\s,
      (\eta P_0-\mathrm{Tr}(\zeta)P_\infty)\s\right).
\end{aligned}
\]
These two rows show that the coordinate matrix of $G_\rho$ is precisely the matrix $H$ defined in \eqref{eq:candidate-tau-matrix}, after substituting $P_\infty=\phi_{I_\infty}$ and $P_0=\phi_{I_0}$.
Since $G_\rho$ is an isomorphism, $H$ is invertible over $L\{\tau\}$.
The coordinate matrix of $G_\rho^{-1}$ is therefore $H^{-1}$.
By \eqref{eq:reverse-blocks},
\[
    H^{-1}=\begin{pmatrix}
        Q_y-\mathrm{Tr}(\zeta)Q_x&-\zeta^{q+1}Q_x\\
        Q_x&Q_y
    \end{pmatrix}.
\]

Conversely, assume (2) holds and let $(Q_x,Q_y)$ be the last row of $H^{-1}$.
Then
\begin{equation}\label{eq:inverse-row}
    (Q_x,Q_y)H=(0,1).
\end{equation}
By \eqref{eq:s-prime}, the pair $(Q_x\s',Q_y\s')$ belongs to $(IM)^{\oplus2}$.
Applying $G_\rho$ and using $t\s'=\eta P_0\s$ gives
\[
\begin{aligned}
    (Q_x\s',Q_y\s')G_\rho
    =\bigl(&Q_x(t\s')-Q_y\s', \zeta^{q+1}Q_x\s'
      +Q_y(t\s'-\mathrm{Tr}(\zeta)\s')\bigr)
    =(0,\s),
\end{aligned}
\]
where the last equality is precisely the two row equations from \eqref{eq:inverse-row} with \eqref{eq:candidate-tau-matrix}.
Applying the inverse $G_\rho^{-1}$ to the above equation yields
\[
    (Q_x\s',Q_y\s')
    =(0,\s)G_\rho^{-1}=(x\s,y\s).
\]
Since $\s'=P_\infty\s$, we have $a\s=Q_aP_\infty\s\in L\{\tau\}\s$ for $a\in\{x,y\}$.
This proves (1).

Under these equivalent conditions, the uniqueness in Proposition~\ref{prop:drinfeld-reconstruction} gives $\phi_a=Q_aP_\infty$ for $a\in\{x,y\}$.
By Lemma~\ref{lem:identify-first-blocks}, $P_\infty=\phi_{I_\infty}$, so \eqref{eq:ideal-isogeny-phi} gives
\[
    \widetilde\phi_a P_\infty=P_\infty\phi_a=P_\infty Q_aP_\infty.
\]
Cancelling the nonzero factor $P_\infty$ on the right yields $\widetilde\phi_a=P_\infty Q_a$.
\end{proof}

\begin{proof}[Proof of Theorem~\ref{thm:A}]
Write $P_\infty$ and $P_0$ as in \eqref{eq:first-block-candidates}.
The constant-term condition gives $A_0=\partial P_\infty\ne0$ and $a_0=\eta(\partial P_0-\partial P_\infty)=(\theta-\eta)A_0$.
Expanding the relation for $P_\infty\s$ gives \eqref{eq:reverse-motive-relation}, so Lemma~\ref{lem:lattice-effective} shows that $(M,\Phi)$ is an effective $\A$-motive of rank $r$ and dimension one.

By Propositions~\ref{prop:generation-criterion} and~\ref{prop:matrix-generation-criterion}, $M=L\{\tau\}\s$ if and only if $H$ is invertible over $L\{\tau\}$.
This equality holds for the associated motive of any Drinfeld module with distinguished generator $\s$.
Conversely, when it holds, Proposition~\ref{prop:drinfeld-reconstruction} reconstructs a rank-$r$ Drinfeld $\A$-module, and Lemma~\ref{lem:identify-first-blocks} shows that it lies on the branch $\eta$.
\end{proof}

\begin{cor}\label{cor:ideal-polynomial-bijection}
The assignment $\phi\mapsto(\phi_{I_\infty},\phi_{I_0})$ induces a bijection between rank-$r$ Drinfeld $\A$-modules over $L$ on the branch $\eta$ in a fixed coordinate and pairs of monic twisted polynomials $P_\infty,P_0\in L\{\tau\}$ of degree $r$ satisfying
\[
    \eta\,\partial P_0=\theta\,\partial P_\infty,\qquad
    H\in\GL_2(L\{\tau\}),
\]
where $H$ is given by \eqref{eq:candidate-tau-matrix}.
\end{cor}
\begin{proof}
By Lemma~\ref{lem:ideal-isogeny} and Corollary~\ref{cor:ideal-polynomial-relation}, the two ideal polynomials of $\phi$ are monic of degree $r$ and satisfy $\eta\,\partial\phi_{I_0}=\theta\,\partial\phi_{I_\infty}\ne0$.
By \eqref{eq:motive-relation} and Proposition~\ref{prop:cyclic-basis}, the motive constructed from this pair is $M_\phi$ with its distinguished generator.
Thus $H$ is invertible by Theorem~\ref{thm:A}.

Conversely, let $P_\infty,P_0$ satisfy the stated conditions.
Since taking constant terms defines a ring homomorphism $L\{\tau\}\to L$, the constant term of $H$ is invertible.
Its first column is $\partial P_\infty(\theta,-1)^{\mathsf T}$, so $\partial P_\infty\ne0$.
Theorem~\ref{thm:A} now gives a Drinfeld $\A$-module on the branch $\eta$, and Lemma~\ref{lem:identify-first-blocks} identifies its ideal polynomials with $P_\infty$ and $P_0$.
By Proposition~\ref{prop:matrix-generation-criterion}, the last row of $H^{-1}$ and $P_\infty$ determine $\phi_x$ and $\phi_y$.
Since $x$ and $y$ generate $\A$ over $\Fq$, this determines $\phi$ uniquely in the fixed coordinate.
\end{proof}

\section{Factorization of the polynomial matrix}\label{sec:matrix-factorization}
In this section we prove Theorem~\ref{thm:B}.
We first conjugate $H$ by a constant matrix to separate the even and odd powers of $\tau$.
When $H$ is invertible, row reduction of the resulting matrix yields a unique alternating factorization.

Throughout this section, fix $\eta\in\{\zeta,\zeta^q\}$ and assume that $A_0=\delta\ne0$ and $a_0=(\theta-\eta)\delta$.
Write $\Delta_\eta=\eta-\eta^q$.

\subsection{The parity form of the polynomial matrix}
For any $P=\sum_j p_j\tau^j\in L\{\tau\}$, define
\[
    P_{\mathrm e}=\sum_{j\text{ even}}p_j\tau^j,
    \qquad
    P_{\mathrm o}=\sum_{j\text{ odd}}p_j\tau^j.
\]
Thus $P=P_{\mathrm e}+P_{\mathrm o}$.
We call $P$ even if $P=P_{\mathrm e}$ and odd if $P=P_{\mathrm o}$.
For $a\in\mathbb F_{q^2}$,
\begin{equation}\label{eq:parity-scalar-rules}
    P_{\mathrm e}a=aP_{\mathrm e},
    \qquad
    P_{\mathrm o}a=a^qP_{\mathrm o}.
\end{equation}

For a matrix $A$ of polynomials, define
\[
    \deg_\tau A:=\max_{i,j} \deg_\tau A_{ij},
    \qquad \deg_\tau0:=-\infty.
\]

\begin{prop}\label{prop:parity-form}
Define
\begin{equation}\label{eq:Crho}
    C_\rho :=\begin{pmatrix}
        0&-\eta^{q+1}\\
        1&\mathrm{Tr}(\eta)
    \end{pmatrix},
\end{equation}
and
\begin{equation}\label{eq:Veigenmatrix}
    V_\eta :=\begin{pmatrix}
        -\eta^q&-\eta\\
        1&1
    \end{pmatrix}.
\end{equation}
\[
    R_1:=\eta P_0-\eta P_\infty=B_\eta,
    \qquad
    R_2:=\eta P_0-\eta^qP_\infty.
\]
Then
\begin{equation}\label{eq:parity-matrix}
    V_\eta^{-1} =\frac1{\Delta_\eta}
    \begin{pmatrix}
        1&\eta\\
        -1&-\eta^q
    \end{pmatrix},
    \qquad
    W:=V_\eta^{-1}H V_\eta =\begin{pmatrix}
        (R_1)_{\mathrm e}&(R_1)_{\mathrm o}\\
        (R_2)_{\mathrm o}&(R_2)_{\mathrm e}
    \end{pmatrix}.
\end{equation}
In particular, $W$ has even diagonal entries and odd off-diagonal entries.
Moreover, $H$ is invertible over $L\{\tau\}$ if and only if $W$ is, and then
\begin{equation}\label{eq:inverse-conjugate}
    H^{-1}=V_\eta W^{-1}V_\eta^{-1}.
\end{equation}
The row degrees of $W$ satisfy
\begin{equation}\label{eq:conjugated-row-degrees}
    \deg_\tau R_1<r,
    \qquad \deg_\tau R_2=r,
    \qquad \LC(R_2)=\Delta_\eta.
\end{equation}
Finally,
\begin{equation}\label{eq:matrix-constant-terms}
    \partial W=\operatorname{diag}(k,\ell),
    \qquad
    k=\delta(\theta-\eta),
    \qquad
    \ell=\delta(\theta-\eta^q),
    \qquad k\ell\ne0.
\end{equation}
\end{prop}
\begin{proof}
Direct multiplication gives
\begin{equation}\label{eq:conjugation-H-C}
    H=(\eta P_0)I_2-P_\infty C_\rho,
    \qquad
    V_\eta^{-1}C_\rho V_\eta =\operatorname{diag}(\eta,\eta^q).
\end{equation}
Thus conjugation by $V_\eta$ diagonalizes $C_\rho$.
Two columns of $V_\eta$ are interchanged by $\tau$-action.
Hence,
\[
    V_\eta^{(j)}=\begin{cases}
        V_\eta ,&j\text{ even},\\[2pt]
        V_\eta \begin{pmatrix}0&1\\1&0\end{pmatrix},&j\text{ odd}.
    \end{cases}
\]
Consequently, for every $P\in L\{\tau\}$,
\begin{equation}\label{eq:polynomial-conjugation}
\begin{aligned}
    V_\eta^{-1}(PI_2)V_\eta
    &=\sum_j p_jV_\eta^{-1}V_\eta^{(j)}\tau^j
    & =\begin{pmatrix}
        P_{\mathrm e}&P_{\mathrm o}\\
        P_{\mathrm o}&P_{\mathrm e}
    \end{pmatrix}.
\end{aligned}
\end{equation}
Applying \eqref{eq:conjugation-H-C} and \eqref{eq:polynomial-conjugation} gives
\[
\begin{aligned}
    V_\eta^{-1}H V_\eta
    &=\begin{pmatrix}
        (\eta P_0)_{\mathrm e}&(\eta P_0)_{\mathrm o}\\
        (\eta P_0)_{\mathrm o}&(\eta P_0)_{\mathrm e}
    \end{pmatrix} -
    \begin{pmatrix}
        (P_\infty)_{\mathrm e}&(P_\infty)_{\mathrm o}\\
        (P_\infty)_{\mathrm o}&(P_\infty)_{\mathrm e}
    \end{pmatrix}
    \operatorname{diag}(\eta,\eta^q).
\end{aligned}
\]
Using \eqref{eq:parity-scalar-rules} and the definitions of $R_1,R_2$ yields \eqref{eq:parity-matrix}, which implies the equivalence of invertibility and \eqref{eq:inverse-conjugate} immediately.

Since $P_\infty,P_0$ are monic of degree $r$, the degree-$r$ terms cancel in $R_1$, while $\LC(R_2)=\Delta_\eta$.
The entries in each row of $W$ have opposite parity, so their leading terms cannot cancel when forming $R_i=(R_i)_{\mathrm e}+(R_i)_{\mathrm o}$.
Hence the row degrees of $W$ are $\deg_\tau R_1$ and $\deg_\tau R_2$.
Finally, taking constant terms in \eqref{eq:parity-matrix} and using \eqref{eq:first-block-candidates} give \eqref{eq:matrix-constant-terms}.
\end{proof}

\subsection{Alternating factorization and inversion}
We now assume that $W$ is invertible.
The parity pattern in \eqref{eq:parity-matrix} is preserved when an odd twisted polynomial multiple of one row is added to the other.
For an odd polynomial $f$, put
\[
    E_{21}(f)=\begin{pmatrix}1&0\\f&1\end{pmatrix},
    \qquad
    E_{12}(f)=\begin{pmatrix}1&f\\0&1\end{pmatrix}.
\]
Thus $E_{21}(f)^{-1}=E_{21}(-f)$ and $E_{12}(f)^{-1}=E_{12}(-f)$.

In a nonzero row with one even and one odd entry, the unique column containing a term of the row degree is called the \emph{leading column}.

\begin{lem}\label{lem:leading-columns}
Let $A\in\GL_2(L\{\tau\})$ have even diagonal entries, odd off-diagonal entries, and $\partial A=I_2$.
Unless both rows are constant, their leading columns coincide, and their degrees differ by a positive odd integer.
\end{lem}
{
\begin{proof}
Write $A=(A_{ij})$. For any row $(g_1,g_2)\in L\{\tau\}^{\oplus 2}$ we have $(g_1,g_2)A=(g_1A_{11}+g_2A_{21},g_1A_{12}+g_2A_{22})$.

Assume first that both rows of $A$ are nonconstant and their leading columns differ.
Put
\[
    n_i=\deg_\tau g_i+ \max\{\deg_\tau A_{i1},\deg_\tau A_{i2}\}.
\]
If $n_1\ne n_2$, the larger one cannot be canceled.
If $n_1=n_2$, the two terms lie in different columns and cannot cancel either.
Hence
\[
    \deg_\tau(g_1A_{1j}+g_2A_{2j})
    =\max\{n_1,n_2\}
\]
for the coordinate in which this maximum occurs.
Since both rows of $A$ are nonconstant, $(g_1,g_2)\ne0$ implies $\max\{n_1,n_2\}>0$.
Thus $(g_1,g_2)A$ cannot be constant.
Taking $(g_1,g_2)$ to be the first row of $A^{-1}$ gives
\[
    (g_1,g_2)A=(1,0),
\]
a contradiction.
The leading columns therefore agree.

If the first row is constant, then $\partial A=I_2$ gives $(A_{11},A_{12})=(1,0)$, and $(g_1,g_2)A=(g_1+g_2A_{21},g_2A_{22})$.
If the second row led in the second column, then $\deg_\tau A_{22}>0$, so $(1,0)$ and $(0,1)$ could not both be obtained.
Thus its leading column must be the first column.
If the second row is constant instead, then $(A_{21},A_{22})=(0,1)$, and the same argument applies after interchanging the rows.

Finally, if $j$ is the common leading column, then $A_{1j}$ and $A_{2j}$ have opposite parity.
Hence $\deg_\tau A_{1j}-\deg_\tau A_{2j}$ is a nonzero odd integer, as required.
\end{proof}
}

By Lemma~\ref{lem:leading-columns}, the leading term of the row of higher degree can be cancelled by subtracting an odd monomial multiple of the other row.
This is the usual skew-polynomial row operation, as in \cite{PRLS}*{Definition~5}.
For general background on uniqueness of standard forms in $\operatorname{GE}_2$ over rings with a degree function, see Cohn \cite{Cohn66}*{Theorem~7.1}.

\begin{prop}\label{prop:alternating-factorization}
Let $W\in\GL_2(L\{\tau\})$ have even diagonal entries and odd off-diagonal entries.
Assume that its first row has degree less than $r$ and its second row has degree $r>0$, and write $\partial W=\operatorname{diag}(k,\ell)$.
Then $k\ell\ne0$, and there are unique nonzero odd polynomials $f_1,\ldots,f_m$ such that
\begin{equation}\label{eq:alternating-factorization}
    W=\operatorname{diag}(k,\ell)E_{21}(f_1)E_{12}(f_2)E_{21}(f_3)\cdots \mathsf E_m(f_m),
\end{equation}
where $\mathsf E_i=E_{21}$ for odd $i$ and $\mathsf E_i=E_{12}$ for even $i$.
Moreover,
\[
    d_i:=\deg_\tau f_i>0\text{ is odd},
    \qquad
    d_1+\cdots+d_m=r.
\]
Conversely, every such product with $k\ell\ne0$ is invertible, has the stated parity pattern, and has row degrees $r-d_1$ and $r$.
\end{prop}
\begin{proof}

We first prove the converse.
Every factor in \eqref{eq:alternating-factorization} is invertible and $\partial W=\operatorname{diag}(k,\ell)$ since $\partial f_i=0$.
The parity pattern is multiplicative.
The only term in the second row containing all factors is $\ell f_1\cdots f_m$, so
\[
    \deg_\tau(W_{21},W_{22})
    =\deg_\tau(\ell f_1\cdots f_m)
    =\sum_i d_i=r.
\]
In the first row, no term contains $f_1$, and the unique term containing all remaining factors is $k f_2\cdots f_m$.
Hence
\[
    \deg_\tau(W_{11},W_{12})
    =\deg_\tau(k f_2\cdots f_m)
    =\sum_{i=2}^m d_i=r-d_1.
\]

We now prove existence.
Applying $\partial$ to $WW^{-1}=I_2$ shows that $\partial W$ is invertible.
Set
\[
    \widehat W=(\partial W)^{-1}W,
    \qquad \partial \widehat W=I_2.
\]
It suffices to factor $\widehat W$ into alternating elementary matrices $E_{21}$ and $E_{12}$.
By Lemma~\ref{lem:leading-columns}, the rows have a common leading column until both are constant.
Write the current matrix as $A=(A_{ij})$.
Suppose the second row has larger degree, and put
\[
    n_2=\deg_\tau(A_{21},A_{22}),\qquad
    n_1=\deg_\tau(A_{11},A_{12}),\qquad e=n_2-n_1.
\]
In the common leading column, let $a$ and $b$ be the coefficients of $\tau^{n_2}$ in the second row and $\tau^{n_1}$ in the first row, respectively.
Then
\[
    E_{21}\left(-\frac{a}{b^{q^e}}\tau^e\right)A
    =
    \begin{pmatrix}
        A_{11}&A_{12}\\[2pt]
        A_{21}&A_{22}
    \end{pmatrix}
    -\frac{a}{b^{q^e}}\tau^e
    \begin{pmatrix}
        0&0\\[2pt]
        A_{11}&A_{12}
    \end{pmatrix}.
\]
This operation fixes the first row and cancels the highest term of $A$ because
\[
    \left(\frac{a}{b^{q^e}}\tau^e\right)b\tau^{n_1}
    =\frac{a}{b^{q^e}}b^{q^e}\tau^{e+n_1}
    =a\tau^{n_2}.
\]
If the first row has higher degree, let $a,b$ denote the leading coefficients of the first and second rows, respectively, and let $e$ be the difference of their degrees. The operation is
\[
    E_{12}\left(-\frac{a}{b^{q^e}}\tau^e\right)A
    =
    \begin{pmatrix}
        A_{11}&A_{12}\\[2pt]
        A_{21}&A_{22}
    \end{pmatrix}
    -\frac{a}{b^{q^e}}\tau^e
    \begin{pmatrix}
        A_{21}&A_{22}\\[2pt]
        0&0
    \end{pmatrix}.
\]
Thus we multiply on the left by $E_{21}$ when the second row has higher degree, and by $E_{12}$ when the first row has higher degree.

Let $h$ be the degree of the fixed row. Continue to reduce the higher row as long as its degree exceeds $h$.
Each step preserves the parity pattern and the constant matrix $I_2$ and strictly lowers the degree of the row being reduced.
When its degree first becomes at most $h$, equality can occur only if both rows are constant, by Lemma~\ref{lem:leading-columns}.
In that case the matrix is $I_2$ and the algorithm stops. Otherwise the two rows exchange their roles.
Within each stage the multipliers have strictly decreasing positive odd exponents.
Their sum
\[
    g=\sum_\nu c_\nu\tau^{j_\nu},\qquad j_1>\cdots>j_n,
\]
is therefore a nonzero odd polynomial.
When the second row is the one being reduced, the whole stage is simply
\[
    E_{21}(-g)A
    =
    \begin{pmatrix}
        A_{11}&A_{12}\\[2pt]
        A_{21}-gA_{11}&A_{22}-gA_{12}
    \end{pmatrix}.
\]
The sum of the row degrees is a nonnegative integer and decreases at every cancellation. Thus after finitely many stages we reach $I_2$.

Let $f_i$ be the odd polynomial obtained at the $i$-th stage.
Then
\[
    \mathsf E_m(-f_m)\cdots E_{21}(-f_1)\widehat W=I_2,\qquad
    \widehat W=\prod_{i=1}^m\mathsf E_i(f_i).
\]
Consequently,
\[
\begin{aligned}
    W
    &=(\partial W)\,E_{21}(f_1)E_{12}(f_2)E_{21}(f_3)\cdots \mathsf E_m(f_m).
\end{aligned}
\]
The row-degree calculation at the beginning of the proof gives
\[
    \sum_{i=1}^m\deg_\tau f_i=\deg_\tau(W_{21},W_{22})=r.
\]
This proves existence.

For uniqueness, applying $\partial$ to any such product recovers $\operatorname{diag}(k,\ell)$.
Suppose $\widehat W$ admits two alternating products of lengths $m,m'$ with factors $\mathsf E_i(f_i)$ and $\mathsf E_i(f'_i)$.
Write $S$ for the row being reduced at the start of a stage and $R$ for the fixed row, of degree $h$.
There is at most one odd polynomial $g$ with $\deg_\tau(S-gR)\leqslant h$.
Indeed, two different choices $g,g'$ would give
\[
 h\geqslant\deg_\tau\bigl((g-g')R\bigr)=\deg_\tau(g-g')+h>h,
\]
since a nonzero odd polynomial has positive degree.
Now remove the first factor of either proposed product.
If a nonempty tail remains, the row-degree calculation at the start of the proof, with the coordinates interchanged for a tail starting with $E_{12}$, shows that the new row has degree strictly less than $h$.
For the empty tail both rows have degree zero.
Thus the first factor in each product gives the unique such $g$, and $f_1=f'_1$.
Cancel this factor and repeat with the roles of the rows interchanged.
A nonempty tail has positive maximum row degree and cannot be $I_2$, so both products end at the same step and agree factor by factor.

\end{proof}

Taking inverses in \eqref{eq:alternating-factorization} gives
\begin{equation}\label{eq:inverse-factorization}
    W^{-1}
    =\mathsf E_m(-f_m)\cdots\mathsf E_1(-f_1)(\partial W)^{-1}.
\end{equation}

\subsection{Recovering the coefficient data and the Drinfeld module}
In Proposition~\ref{prop:alternating-factorization}, the scalars $k,\ell\in L^\times$ are arbitrary.
But for $W$ arising from a pair of ideal polynomials, they are constrained by \eqref{eq:conjugated-row-degrees} and \eqref{eq:matrix-constant-terms}.
We show that these conditions determine $k$ and $\ell$ uniquely from $f_1,\ldots,f_m$.

\begin{lem}\label{lem:scalar-factors}
Fix nonzero odd polynomials $f_1,\ldots,f_m$ with $\sum_i\deg_\tau f_i=r$, and put $\Lambda=\LC(f_1\cdots f_m)$.
For arbitrary $k,\ell\in L^\times$, form $W$ by \eqref{eq:alternating-factorization}, let $R_1,R_2$ be its row sums, and define
\begin{equation}\label{eq:recover-polynomials-rows}
\begin{aligned}
    P_\infty&=(\Delta_\eta)^{-1}(R_2-R_1),\\
    \eta P_0&=(\Delta_\eta)^{-1}(\eta R_2-\eta^qR_1).
\end{aligned}
\end{equation}
Then $P_\infty$ and $P_0$ are monic and satisfy $\partial(\eta P_0)=\theta\,\partial P_\infty$ if and only if
\[
    \ell\Lambda=\Delta_\eta,
    \qquad
    \frac{k}{\ell}
    =\frac{\theta-\eta}{\theta-\eta^q}.
\]
Under these conditions, both polynomials have degree $r$, and
\begin{equation}\label{eq:factorization-constants}
\begin{aligned}
    \delta&:=\partial P_\infty
      =\frac{\Delta_\eta}{(\theta-\eta^q)\Lambda}\ne0,\\
    k&=\delta(\theta-\eta),
    \qquad
    \ell=\delta(\theta-\eta^q).
\end{aligned}
\end{equation}
In particular, $\delta,k,\ell$ are uniquely determined by the factors $f_i$.
\end{lem}

\begin{proof}
Proposition~\ref{prop:alternating-factorization} gives $\deg_\tau R_1<r$, $\deg_\tau R_2=r$, and $\LC(R_2)=\ell\Lambda$.
Hence \eqref{eq:recover-polynomials-rows} gives polynomials of degree $r$ with
\[
    \LC(P_\infty)=\LC(P_0)=\frac{\ell\Lambda}{\Delta_\eta}.
\]
They are monic if and only if $\ell\Lambda=\Delta_\eta$.

Since $\partial R_1=k$ and $\partial R_2=\ell$,
\[
    \partial P_\infty=\frac{\ell-k}{\Delta_\eta},
    \qquad
    \partial(\eta P_0)=\frac{\eta \ell-\eta^q k}{\Delta_\eta}.
\]
Thus $\partial(\eta P_0)=\theta\partial P_\infty$ holds if and only if
$\eta\ell-\eta^q k=\theta(\ell-k)$, or equivalently
\[
     \frac{k}{\ell}=\frac{\theta-\eta}{\theta-\eta^q}.
\]
Together with $\ell\Lambda=\Delta_\eta$, this determines $\ell$ and $k$ uniquely.
Finally,
\[
    \delta=\frac{\ell-k}{\Delta_\eta}
    =\frac{\ell}{\Delta_\eta}\left(1-\frac k\ell\right)
    =\frac{\ell}{\theta-\eta^q}
    =\frac{\Delta_\eta}{(\theta-\eta^q)\Lambda}\ne0.
\]
The remaining identities in \eqref{eq:factorization-constants} follow immediately.
\end{proof}

\begin{proof}[Proof of Theorem~\ref{thm:B}]
Let $f_1,\ldots,f_m$ be nonzero odd twisted polynomials of total $\tau$-degree $r$.
With $k,\ell$ as in the theorem, form $W$ by \eqref{eq:alternating-factorization} and define $P_\infty,P_0$ from its row sums by \eqref{eq:recover-polynomials-rows}.
By Lemma~\ref{lem:scalar-factors}, both polynomials are monic of degree $r$ and satisfy $\eta\,\partial P_0=\theta\,\partial P_\infty\ne0$.

Let $H$ be the matrix associated with this pair.
By Propositions~\ref{prop:parity-form} and~\ref{prop:alternating-factorization}, $V_\eta^{-1}HV_\eta$ and $W$ have the same row sums and the same parity pattern.
The even and odd parts of each row sum determine the two entries of that row, so $V_\eta^{-1}HV_\eta=W$.
Hence $H$ is invertible, and Corollary~\ref{cor:ideal-polynomial-bijection} gives a unique Drinfeld $\A$-module $\phi$ on the branch $\eta$ in the fixed coordinate with these ideal polynomials.
Equations~\eqref{eq:inverse-conjugate} and~\eqref{eq:inverse-factorization} give the displayed expression for $H^{-1}$, and Proposition~\ref{prop:matrix-generation-criterion} gives the formulas for $\phi_x$ and $\phi_y$.

Conversely, given such a module $\phi$, take $P_\infty=\phi_{I_\infty}$ and $P_0=\phi_{I_0}$.
By Corollary~\ref{cor:ideal-polynomial-bijection}, the associated matrix $H$ is invertible.
Propositions~\ref{prop:parity-form} and~\ref{prop:alternating-factorization} give a unique factorization of $W=V_\eta^{-1}HV_\eta$ as in \eqref{eq:alternating-factorization}, with $\sum_i\deg_\tau f_i=r$.
The row sums $R_1=\eta P_0-\eta P_\infty$ and $R_2=\eta P_0-\eta^qP_\infty$ recover the original pair by \eqref{eq:recover-polynomials-rows}.
Lemma~\ref{lem:scalar-factors} forces $k$ and $\ell$ to have the stated values.
The two constructions are therefore inverse to each other.
\end{proof}

\section{Moduli spaces and factorization strata}\label{sec:moduli-scalar-conjugation}
In this section we prove Theorem~\ref{thm:C}.
Fix the branch $\eta$ and work over $K_\theta=\Fqq(\theta)$.
To classify rank-$r$ Drinfeld $\A$-modules up to isomorphism, we first determine how scalar conjugation acts on the ideal polynomials and the ordered factors.


\subsection{Scalar conjugation and the coefficient scheme}\label{subsec:coefficient-scheme}
Let $L$ be an algebraically closed extension of $K_\theta$, and let $\phi$ be a rank-$r$ Drinfeld $\A$-module over $L$ on the branch $\eta$.
Write $P_\epsilon=\phi_{I_\epsilon}$ for $\epsilon\in\{\infty,0\}$.

\begin{lem}\label{lem:scalar-conjugation-parameters}
Let $\lambda\in L^\times$ and let $\phi^\lambda$ be defined by \eqref{eq:scalar-conjugation-convention}.
Then
\begin{equation}\label{eq:ideal-polynomials-scalar-action}
    P_\epsilon^\lambda:=(\phi^\lambda)_{I_\epsilon}
    =\lambda^{-q^r}P_\epsilon\lambda
    \qquad(\epsilon\in\{\infty,0\}).
\end{equation}
Consequently, the coefficients in \eqref{eq:first-block-candidates} satisfy
\begin{equation}\label{eq:coefficient-scalar-weights}
    A_i^\lambda=\lambda^{q^i-q^r}A_i,
    \qquad
    a_i^\lambda=\lambda^{q^i-q^r}a_i,
    \qquad
    \delta^\lambda=\lambda^{1-q^r}\delta.
\end{equation}
The ordered factors of $\phi^\lambda$ are given by
\begin{equation}\label{eq:factorization-scalar-action}
    f_i^\lambda=\lambda^{-1}f_i\lambda,
    \qquad
    f_{i,j}^\lambda=\lambda^{q^j-1}f_{i,j}
    \quad\text{if }f_i=\sum_{j\text{ odd}}f_{i,j}\tau^j.
\end{equation}
\end{lem}
\begin{proof}
For $\epsilon\in\{\infty,0\}$, \eqref{eq:scalar-conjugation-convention} gives
\[
\begin{aligned}
    \sum_{a\in I_\epsilon}L\{\tau\}\phi_a^\lambda
    =\sum_{a\in I_\epsilon}(L\{\tau\}\lambda^{-1})\phi_a\lambda
    = L\{\tau\} (\phi_{I_\epsilon} \lambda).
\end{aligned}
\]
Since $P_\epsilon=\phi_{I_\epsilon}$ is monic of $\tau$-degree $r$, the leading
coefficient of $P_\epsilon\lambda$ is $\lambda^{q^r}$. Multiplication on the left
by $\lambda^{-q^r}$ gives the unique monic generator $(\phi^\lambda)_{I_\epsilon}$
of this ideal, proving \eqref{eq:ideal-polynomials-scalar-action}.
For each $j$, we have
\[
    \lambda^{-q^r}(p_j\tau^j)\lambda
    =\lambda^{q^j-q^r}p_j\tau^j,
\]
giving \eqref{eq:coefficient-scalar-weights}.

To determine the ordered factors of $\phi^\lambda$, recall that $\widehat W=(\partial W)^{-1}W$.
By \eqref{eq:ideal-polynomials-scalar-action} and \eqref{eq:parity-matrix},
\[
    W^\lambda=\lambda^{-q^r}W\lambda,
    \qquad
    \partial(W^\lambda)=\lambda^{1-q^r}\partial W,
    \qquad
    \widehat W^\lambda=\lambda^{-1}\widehat W\lambda.
\]
Since $\lambda^{-1}\mathsf E_i(f_i)\lambda=\mathsf E_i(\lambda^{-1}f_i\lambda)$, uniqueness in Proposition~\ref{prop:alternating-factorization} proves \eqref{eq:factorization-scalar-action}.
\end{proof}

In particular, \eqref{eq:factorization-scalar-action} shows that the factorization type
\[
    \mathbf d=(\deg_\tau f_1,\ldots,\deg_\tau f_m)
\]
is invariant under scalar conjugation and hence depends only on the isomorphism class of $\phi$.

To treat all factorization types simultaneously, we construct a parameter space using the coefficients of the ideal polynomials $P_\infty$ and $P_0$.

Recall from Definition~\ref{def:branch} that the branch $\eta$ is characterized by
\begin{equation}\label{eq:branch-leading-ratio}
    \LC(\phi_y)=\eta^{q^r}\LC(\phi_x).
\end{equation}

Let $P_\infty$ and $P_0$ be as in \eqref{eq:first-block-candidates}, with $A_0=\delta\ne0$ and $a_0=(\theta-\eta)\delta$.
By Corollary~\ref{cor:ideal-polynomial-bijection}, these are the ideal polynomials of a Drinfeld module on the branch $\eta$ if and only if the matrix $H$ in \eqref{eq:candidate-tau-matrix} is invertible over $L\{\tau\}$.
We express this condition by polynomial equations in $\delta,A_i,a_i$.

Set
\[
    B_r=K_\theta[\delta,\delta^{-1},A_1,\ldots,A_{r-1},a_1,\ldots,a_{r-1}]
\]
and write $H=\sum_{i=0}^r H_i\tau^i$ over $B_r$.
By \eqref{eq:conjugation-H-C} and \eqref{eq:Crho},
\[
    H_0=\delta(\theta I_2-C_\rho),\qquad
    \det H_0=\delta^2(\theta-\eta)(\theta-\eta^q)\in B_r^\times.
\]
Since $H_0\in\GL_2(B_r)$, the matrix $H$ admits a unique two-sided inverse in $\operatorname{Mat}_2(B_r[[\tau]])$.
Here $B_r[[\tau]]$ is the twisted formal power series ring. 
Write
\[
    H^{-1}=\sum_{j\geqslant0}T_j\tau^j.
\]
Comparing the coefficients of $\tau^n$ in $H(\sum_{j\geqslant0}T_j\tau^j)=I_2$ gives
\begin{equation}\label{eq:formal-inverse-recursion}
    T_0=H_0^{-1},\qquad
    T_n=-H_0^{-1}\sum_{i=1}^{\min(n,r)}H_iT_{n-i}^{(i)}
    \quad(n\geqslant1),
\end{equation}
where $T^{(i)}$ denotes entrywise $q^i$-th powers.

At a geometric point where $H$ is invertible over $L\{\tau\}$, \eqref{eq:inverse-conjugate} and Proposition~\ref{prop:alternating-factorization} give
\begin{equation}\label{eq:inverse-degree-bound}
\begin{aligned}
    H^{-1}
      &=V_\eta \mathsf E_m(-f_m)\cdots \mathsf E_1(-f_1)(\partial W)^{-1}V_\eta^{-1},\\
    \deg_\tau H^{-1}
      &\leqslant \sum_{i=1}^m\deg_\tau f_i=r.
\end{aligned}
\end{equation}
Since the bound in \eqref{eq:inverse-degree-bound} is independent of the factorization type, it suffices to consider the truncation
\[
    T_{\leqslant r}:=\sum_{j=0}^r T_j\tau^j.
\]
The product $H T_{\leqslant r}-I_2$ has degree at most $2r$, and its coefficients in degrees at most $r$ vanish by \eqref{eq:formal-inverse-recursion}.
Let $\mathfrak a_r\subset B_r$ be the ideal generated by the entries of the remaining coefficient matrices.
By the twisted multiplication rule, the corresponding equations are
\begin{equation}\label{eq:coefficient-scheme-equations}
    \sum_{i=j-r}^{r} H_i T_{j-i}^{(i)}=0
    \qquad(r<j\leqslant 2r).
\end{equation}

We take the reduced structure since the moduli problem is restricted to reduced bases.
Define $\mathscr{R}_r=B_r/\sqrt{\mathfrak a_r}$ and $\mathcal X_r=\Spec \mathscr{R}_r$.
Over $\mathscr{R}_r$ the polynomial $T_{\leqslant r}$ is a right inverse.
Multiplication by the formal inverse shows that it is the formal inverse itself.
Thus
\begin{equation}\label{eq:universal-polynomial-inverse}
    H T_{\leqslant r}=T_{\leqslant r}H=I_2.
\end{equation}

We now describe the families parametrized by $\mathcal X_r$.
Let $B$ be a reduced $K_\theta$-algebra, with $\iota_B:\A\to K_\theta\to B$ induced by $t\mapsto\theta$.
We use Definition~\ref{def:drinfeld-module} with $(L,\iota)$ replaced by $(B,\iota_B)$ and require $\LC(\phi_a)\in B^\times$ for every $0\ne a\in\A$.
Thus $\phi_a$ has the prescribed $\tau$-degree in every geometric fiber.

\begin{lem}\label{lem:coefficient-scheme}
\begin{enumerate}[label=\textup{(\arabic*)},leftmargin=2.5em]
    \item The coefficients $\delta,A_i,a_i$ define an $L$-point of $\mathcal X_r$ if and only if the matrix $H$ formed from \eqref{eq:first-block-candidates} and \eqref{eq:candidate-tau-matrix} is invertible over $L\{\tau\}$.
    These are precisely the coefficient presentations of rank-$r$ Drinfeld modules on the fixed branch with a chosen generator $\s$.
    \item For every reduced $K_\theta$-algebra $B$, there is a natural bijection between morphisms $\Spec B\to\mathcal X_r$ and rank-$r$ Drinfeld modules over $B$ on this branch with a chosen coordinate on $\mathbb G_{a,B}$.
\end{enumerate}
\end{lem}
\begin{proof}
For (1), an $L$-point gives a polynomial inverse by \eqref{eq:universal-polynomial-inverse}.
Conversely, if $H$ is invertible, \eqref{eq:inverse-degree-bound} bounds the degree of its inverse by $r$.
Its coefficients must therefore be those of $T_{\leqslant r}$, so \eqref{eq:coefficient-scheme-equations} holds.
Propositions~\ref{prop:matrix-generation-criterion} and~\ref{prop:drinfeld-reconstruction}, together with Lemma~\ref{lem:identify-first-blocks}, identify these coefficients with presentations of rank-$r$ Drinfeld modules.

For (2), let $h:\Spec B\to\mathcal X_r$ be given, and pull back the coefficients along the corresponding map $\mathscr{R}_r\to B$.
Following Proposition~\ref{prop:matrix-generation-criterion}, take the last row of the inverse in \eqref{eq:universal-polynomial-inverse} and put
\begin{equation}\label{eq:universal-module-polynomials}
    (Q_x,Q_y)=(0,1)T_{\leqslant r},\qquad
    \phi_x=Q_xP_\infty,\qquad
    \phi_y=Q_yP_\infty .
\end{equation}
At each geometric point these are the $x$- and $y$-polynomials of the module in (1).
Since $B$ is reduced, the map
\[
    B\longrightarrow
    \prod_{\mathfrak p\in\Spec B}\overline{\kappa(\mathfrak p)}
\]
is injective.
Thus $\phi_x$ and $\phi_y$ commute and satisfy \eqref{eq:rho} over $B$, and so define a homomorphism on $\A$.
Moreover, the coefficients above degree $r\dim_{\Fq}(\A/(a))$ of $\phi_a$ vanish for each nonzero $a$.
The leading coefficient of $\phi_a$ is nonzero in every residue field, hence a unit.
The constant terms and \eqref{eq:branch-leading-ratio} can likewise be checked on geometric fibers.
Thus we obtain a rank-$r$ Drinfeld module $\phi:\A\to B\{\tau\}$ on the branch $\eta$.

Conversely, let $\phi:\A\to B\{\tau\}$ be a rank-$r$ Drinfeld module on this branch in a chosen coordinate.
We recover $P_\infty,P_0$ from the ideal torsion subgroups
\[
    G_\infty=\ker\phi_x\cap\ker\phi_y,
    \qquad
    G_0=\ker(\eta^{q+1}\phi_x-1)\cap\ker\phi_y.
\]
The kernel of $\phi_y$ is finite \'etale since its leading coefficient and its derivative $y(\theta)$ are units.
The commuting operators $\phi_x$ and $\eta^{q+1}\phi_x-1$ act on this kernel.
Their kernels there are finite \'etale, as is seen after an \'etale base change making the group and both endomorphisms constant.

For $\epsilon\in\{\infty,0\}$ and $\mathfrak p\in\Spec B$, $G_\epsilon(\overline{\kappa(\mathfrak p)})$ is the kernel of $(\phi^{(\mathfrak p)})_{I_\epsilon}$.
Lemma~\ref{lem:ideal-isogeny} gives $\deg_Z(\phi^{(\mathfrak p)})_{I_\epsilon}(Z)=q^r$, and separability gives $|G_\epsilon(\overline{\kappa(\mathfrak p)})|=q^r$.
Hence $G_\epsilon$ has rank $q^r$ over $\Spec B$.

{
As intersections of kernels of endomorphisms of $\mathbb G_{a,B}=\Spec B[Z]$, the groups $G_\epsilon$ are closed subgroup schemes of $\mathbb G_{a,B}$.
Let $C_\epsilon$ be the coordinate ring of $G_\epsilon$, and let $z_\epsilon\in C_\epsilon$ be the restriction of the coordinate $Z$ under this inclusion.
}
Multiplication by $z_\epsilon$ on the finite locally free $B$-module $C_\epsilon$ has a characteristic polynomial $Q_\epsilon(T)\in B[T]$.
On a geometric fiber, evaluation at the torsion points diagonalizes this multiplication.
Consequently,
\[
    Q_\epsilon(T)\otimes_B\overline{\kappa(\mathfrak p)}
      =\prod_{\alpha\in G_\epsilon(\overline{\kappa(\mathfrak p)})}
        (T-\alpha)
      =(\phi^{(\mathfrak p)})_{I_\epsilon}(T).
\]
Thus $Q_\epsilon(T)$ recovers the monic ideal polynomial on each geometric fiber.
Reducedness gives
\[
    Q_\epsilon(T)=T^{q^r}+\sum_{j=0}^{r-1}p_{\epsilon,j}T^{q^j}
\]
over $B$, and separability gives $p_{\epsilon,0}\in B^\times$.
Set $P_\epsilon=\tau^r+\sum_{j=0}^{r-1}p_{\epsilon,j}\tau^j$.
Comparing with \eqref{eq:first-block-candidates} gives $A_i=p_{\infty,i}$ and $a_i=\eta(p_{0,i}-p_{\infty,i})$ for $0\leqslant i<r$, with $\delta=A_0\in B^\times$.
By part~(1), these coefficients satisfy \eqref{eq:coefficient-scheme-equations} on every geometric fiber.
Since $B$ is reduced, the equations hold in $B$.
The coefficients therefore define a morphism $h:\Spec B\to\mathcal X_r$.

Both constructions are natural in $B$ and inverse on geometric fibers.
By part~(1) and reducedness, both composites are identities over $B$.
\end{proof}

\subsection{The coarse moduli space}\label{subsec:coarse-moduli-space}
The general construction of Drinfeld modular varieties uses quotients of finite-level moduli schemes \cite{Pink13}*{Section~1}.
At level one the determinant indexes the geometric connected components by the ideal class group \cite{HartlYu}*{Proposition~2.5(2)}, which has order two in our setting.

On the fixed branch $\eta$, we construct the coarse moduli space directly from $\mathcal X_r$ by normalizing the leading coefficient of $\phi_x$ and taking the quotient by the remaining scalar action.

By Lemma~\ref{lem:coefficient-scheme}(2), the identity morphism of $\mathcal X_r$ corresponds to a universal Drinfeld module $\phi^{\mathrm{univ}}$ over $\mathscr{R}_r$ with the polynomials in \eqref{eq:universal-module-polynomials}.
The leading coefficient of the universal $x$-polynomial is the unit
\[
    \omega_x=\LC(\phi_x^{\mathrm{univ}})
      =\LC(Q_xP_\infty)\in \mathscr{R}_r^\times .
\]
For a family $\phi$ classified by $h:\Spec B\to\mathcal X_r$, we write $\omega_x(\phi)=h^*\omega_x=\LC(\phi_x)$.

Under scalar conjugation by $\lambda\in B^\times$ as in \eqref{eq:scalar-conjugation-convention}, we have
\begin{equation}\label{eq:leading-coefficient-weight}
    \omega_x(\phi^\lambda)=\lambda^N \omega_x(\phi),\qquad N=q^{2r}-1 .
\end{equation}
Let $\mathcal X_r^1=\Spec(\mathscr{R}_r/(\omega_x-1))$.
It parametrizes Drinfeld modules on the fixed branch with a chosen linear
coordinate in which $\phi_x$ is monic.
By \eqref{eq:leading-coefficient-weight},
\begin{equation}\label{eq:normalizing-scalar-equations}
    \omega_x(\phi^\lambda)=1\quad\text{if and only if}\quad
    \lambda^N=\omega_x(\phi)^{-1}.
\end{equation}
By \eqref{eq:leading-coefficient-weight}, a scalar preserves the normalization $\omega_x=1$ if and only if its $N$th power is $1$.
Put
\[
    \mu_N=\Spec\bigl(K_\theta[t]/(t^N-1)\bigr),
    \qquad
    \mu_N(B)=\{\lambda\in B:\lambda^N=1\}.
\]
The weights in \eqref{eq:coefficient-scalar-weights} define the scalar action on $\mathcal X_r$ as a scheme morphism, since $\mathbb G_m\times\mathcal X_r$ is reduced and stability can be checked on geometric points. The equality \eqref{eq:leading-coefficient-weight} holds on this product and restricts the action to a $\mu_N$-action on $\mathcal X_r^1$.

Adjoining a root of $z^N=\omega_x^{-1}$ gives a finite \'etale cover $\widetilde{\mathcal X}_r\to\mathcal X_r$ over which normalization is possible.
By \eqref{eq:leading-coefficient-weight} and \eqref{eq:normalizing-scalar-equations}, $(\phi,z)\mapsto(\phi^z,z)$ gives
\[
    \widetilde{\mathcal X}_r
    \cong\mathcal X_r^1\times\mathbb G_m.
\]
The inverse on the product is $(\psi,z)\mapsto(\psi^{z^{-1}},z)$, using the action on $\mathcal X_r$. Thus this is an isomorphism of schemes even before reducedness of the slice has been established.
The cover is reduced because it is \'etale over the reduced scheme $\mathcal X_r$. Its product description implies that $\mathcal X_r^1$ is reduced.

\begin{prop}\label{prop:coarse-moduli-quotient}
The coarse moduli scheme for rank-$r$ Drinfeld modules on the fixed branch over reduced bases is
\[
    \mathcal M_{r,\eta}
       =\Spec\bigl(\Gamma(\mathcal X_r^1,\OO)^{\mu_N}\bigr).
\]
For every algebraically closed extension $L/K_\theta$, its $L$-points are in bijection with the $L$-isomorphism classes of these modules.
\end{prop}
\begin{proof}
Let $L/K_\theta$ be algebraically closed.
By Lemma~\ref{lem:coefficient-scheme}, choosing a coordinate for a module on the fixed branch gives a point of $\mathcal X_r(L)$.
Since $\omega_x(\phi)\ne0$, we can solve $\lambda^N=\omega_x(\phi)^{-1}$ in $L$.
By \eqref{eq:normalizing-scalar-equations}, the resulting $\phi^\lambda$ belongs to $\mathcal X_r^1(L)$.
Now suppose that $\phi$ and $\psi$ both belong to $\mathcal X_r^1(L)$.
By \eqref{eq:scalar-conjugation-convention} they are isomorphic if and only if $\psi=\phi^\lambda$ for some $\lambda\in L^\times$.
In that case \eqref{eq:leading-coefficient-weight} gives $1=\omega_x(\psi)=\lambda^N \omega_x(\phi)=\lambda^N$.
Conversely, conjugation by any $\lambda\in\mu_N(L)$ gives an isomorphic normalized module.
Thus each geometric isomorphism class meets $\mathcal X_r^1(L)$ in exactly one $\mu_N(L)$-orbit.

Consider the morphism from $\mathcal X_r^1$ to the displayed spectrum of invariants.
After extension to $\mathbb F_{q^{2r}}(\theta)$, the group $\mu_N$ is constant, so the morphism is a finite surjective categorical quotient \cite{Mustata}*{Proposition~1.1 and Remark~1.2}.
Each fiber of the induced map on $L$-points is a single $\mu_N(L)$-orbit.
These conclusions hold over $K_\theta$ as well.
Indeed, invariants are the equalizer of the coaction and the trivial coaction, so they commute with the flat field extension.
Moreover, the unique factorization of an invariant morphism over the splitting field agrees with each of its Galois conjugates and therefore descends.
The description of the orbits above now proves the assertion about $L$-points.

It remains to verify the universal property for families over reduced bases.
Given such a family, choose a coordinate locally on its line bundle and adjoin a root of $z^N=\omega_x(\phi)^{-1}$ as in \eqref{eq:normalizing-scalar-equations}.
The resulting normalized modules give local maps to $\mathcal X_r^1$.
On overlaps their coordinates differ by a unit whose $N$th power is $1$, by \eqref{eq:leading-coefficient-weight}.
The local maps therefore agree after composition with the quotient and descend to a morphism from the base to $\mathcal M_{r,\eta}$.
This construction commutes with base change.

Suppose now that to every such family one assigns a morphism from its base to a scheme $Z$, compatibly with base change and isomorphisms.
Applied to the normalized universal module, the assignment gives a map $\mathcal X_r^1\to Z$.
This map is $\mu_N$-invariant because scalar conjugation gives isomorphic families.
By the categorical quotient property it factors uniquely through $\mathcal M_{r,\eta}$.
For an arbitrary family this factorization gives the assigned map after the local normalization just used, hence on its base by descent.
\end{proof}

\subsection{Factorization strata}\label{subsec:factorization-strata}

Fix a composition $\mathbf d=(d_1,\ldots,d_m)$ of $r$ into positive odd parts.
We show that the locus of type $\mathbf d$ is locally closed in $\mathcal X_r$ and that the coefficients of the ordered factors are regular functions on this locus.

The factors $f_i=\sum_{1\leqslant j\leqslant d_i,\ j\text{ odd}} f_{i,j}\tau^j$ of degrees $d_i$ have parameter space
\begin{equation}\label{eq:factorization-parameter-space}
\begin{aligned}
    \mathcal P_{\mathbf d}
       &=\Spec K_\theta\bigl[f_{i,j},\,f_{i,d_i}^{-1}
             \mid 1\leqslant i\leqslant m,\ 1\leqslant j\leqslant d_i,\ j\text{ odd}\bigr]\\
       &\cong(\mathbb G_m)^m\times\mathbb A^{(r-m)/2}.
\end{aligned}
\end{equation}
The leading coefficient of $f_1\cdots f_m$ is a unit here.
We may therefore use \eqref{eq:factorization-constants} to determine $\delta,k,\ell$, form $W$ by \eqref{eq:alternating-factorization}, and read off $P_\infty,P_0$ by \eqref{eq:recover-polynomials-rows}.
By Lemma~\ref{lem:coefficient-scheme} this gives a morphism $\iota_{\mathbf d}:\mathcal P_{\mathbf d}\to\mathcal X_r$.

\begin{prop}\label{prop:factorization-loci}
The morphism $\iota_{\mathbf d}$ identifies $\mathcal P_{\mathbf d}$ with a locally closed reduced subscheme $\mathcal X_{\mathbf d}$ of $\mathcal X_r$.
These subschemes are stable under scalar conjugation and partition the geometric points of $\mathcal X_r$.
Their images in $\mathcal M_{r,\eta}$ are locally closed, with reduced structures given by
\begin{equation}\label{eq:factorization-locus-quotient}
    \mathcal Q_{\mathbf d}
      =\Spec\bigl(\Gamma(\mathcal P_{\mathbf d},\OO)^{\mathbb G_m}\bigr),
    \qquad \operatorname{wt}(f_{i,j})=q^j-1.
\end{equation}
In particular, $\dim\mathcal Q_{\mathbf d}=(r+m)/2-1$.
\end{prop}

\begin{proof}
Fix $\mathbf d=(d_1,\ldots,d_m)$.
By Lemma~\ref{lem:coefficient-scheme} and Theorem~\ref{thm:B}, a geometric point of $\mathcal X_r$ lies in the image of $\iota_{\mathbf d}$ if and only if its factors satisfy $\deg_\tau f_i=d_i$ for all $i$.
Uniqueness of the factorization gives the partition on geometric points, and \eqref{eq:factorization-scalar-action} preserves each $d_i$, so every part is stable under scalar conjugation.

We now construct the inverse of $\iota_{\mathbf d}$ on its image.
Form $\widehat W=(\partial W)^{-1}W$ using \eqref{eq:matrix-constant-terms}, and let $\mathbf r_0,\mathbf r_1$ be its second and first rows.
Removing the $i$-th factor gives
\begin{equation}\label{eq:factorization-degree-tests}
    \mathbf r_{i+1}=\mathbf r_{i-1}-f_i\mathbf r_i,\qquad
    \deg_\tau\mathbf r_i=r-\sum_{j=1}^{i}d_j
    \quad(1\leqslant i\leqslant m).
\end{equation}
At step $i$, put $h=\deg_\tau\mathbf r_i$, and let $b$ be the coefficient of $\tau^h$ in the leading column $p$ of $\mathbf r_i$.
Starting with $S=\mathbf r_{i-1}$, take $e=d_i,d_i-2,\ldots,1$ in turn.
At each step, divide the coefficient of $\tau^{h+e}$ in the current entry $S_p$ by $b^{q^e}$ to obtain $g_e$, then perform the row operation
\begin{equation}\label{eq:regular-row-cancellation}
    S\longleftarrow S-g_e\tau^e\mathbf r_i.
\end{equation}
The degree and parity determine $p$, and $b$ is invertible where the prescribed degree is attained.
Requiring the coefficients above that degree to vanish and $b$ to be nonzero gives a locally closed condition.
All $g_e$ and the next row are regular there, so the next degree condition can be imposed.
Induction gives a locally closed locus, which we equip with the reduced structure.
At a geometric point passing the tests, take the factorization of Proposition~\ref{prop:alternating-factorization}.
Once the first $i-1$ factors have been recovered, the row degrees of the remaining product give
$\deg_\tau f_i=\deg_\tau\mathbf r_{i-1}-\deg_\tau\mathbf r_i=d_i$,
where the last equality is the degree test in \eqref{eq:factorization-degree-tests}.
Thus \eqref{eq:regular-row-cancellation} recovers $f_i$.
Indeed, after subtracting the higher terms of $f_i\mathbf r_i$, the coefficient in degree $h+e$ of column $p$ is $f_{i,e}b^{q^e}$, since the final remainder has degree at most $h$.
At the last step $h=0$, both remaining rows are constant after the subtraction.
Conversely, every product of type $\mathbf d$ passes the tests by \eqref{eq:factorization-degree-tests}.
Thus the recovery map and $\iota_{\mathbf d}$ are inverse on geometric points.
The two composites are identities of morphisms because the schemes are reduced and separated.

Identify $\mathcal P_{\mathbf d}$ with its image.
Its intersection with $\mathcal X_r^1$ is reduced by the same normalization argument as for $\mathcal X_r^1$, using the cover $\xi^N=\omega_x^{-1}$.
In $\mathcal X_r^1$ this intersection is locally closed, and its closure and boundary are invariant closed subsets.
The finite quotient in Proposition~\ref{prop:coarse-moduli-quotient} maps the closure and the boundary to closed sets.
Since each fiber of the map on geometric points is a single orbit, the image of the intersection is the difference of these two closed sets.
It is therefore locally closed.
On this image the reduced structure is the quotient of $\mathcal P_{\mathbf d}\cap\mathcal X_r^1$.
Indeed, after removing the boundary, restriction to invariant closed subsets commutes with taking invariants on affine opens.
After splitting $\mu_N$, this follows by averaging over its $N$ elements, since $N$ is invertible.

It remains to identify the functions on the quotient.
Restriction to the normalized locus induces an isomorphism
\[
    \Gamma(\mathcal P_{\mathbf d},\OO)^{\mathbb G_m}
    \xrightarrow{\sim}
    \Gamma(\mathcal P_{\mathbf d}\cap\mathcal X_r^1,\OO)^{\mu_N}.
\]
Indeed, a $\mu_N$-invariant function on the normalized locus can be evaluated after an \'etale-local choice of a normalizing scalar.
Any two such choices differ by an element of $\mu_N$, so the resulting function descends to $\mathcal P_{\mathbf d}$.
If $\xi$ normalizes $\phi$, then $\lambda^{-1}\xi$ normalizes $\phi^\lambda$, which shows that the descended function is $\mathbb G_m$-invariant.
Since $\mathcal P_{\mathbf d}\cap\mathcal X_r^1$ is affine, this identifies its quotient coordinate ring with $\Gamma(\mathcal P_{\mathbf d},\OO)^{\mathbb G_m}$.
The weights are given by \eqref{eq:factorization-scalar-action}.

Finally, $f_{1,d_1}$ is invertible of weight $q^{d_1}-1$.
Every geometric orbit therefore has finite stabilizer and dimension one.
The dimension formula gives
\[
    \dim\mathcal Q_{\mathbf d}
    =\dim\mathcal P_{\mathbf d}-1
    =\frac{r+m}{2}-1.
\]
\end{proof}

The finite stabilizers occurring in the preceding proof can be determined explicitly.
Let $\phi$ be a geometric point of $\mathcal X_{\mathbf d}$ with ordered factors $f_1,\ldots,f_m$.
By \eqref{eq:factorization-scalar-action}, a scalar $\lambda$ fixes $\phi$ if and only if $\lambda^{q^j-1}=1$ whenever $f_{i,j}\ne 0$.
Hence
\begin{equation}\label{eq:factorization-automorphism-group}
    \operatorname{Aut}(\phi)
    =\bigcap_{f_{i,j}\ne 0}\mu_{q^j-1}
    =\mu_{q^h-1},
    \qquad
    h=\gcd\{\,j : f_{i,j}\ne 0 \text{ for some }i\,\}.
\end{equation}

We next use the weights in \eqref{eq:factorization-locus-quotient} to describe the structure of $\mathcal Q_{\mathbf d}$.
Put $\nu_j=(q^j-1)/(q-1)$ for $j\geqslant1$.

\begin{prop}\label{prop:stratum-structure}
Let $g=\gcd(d_1,\ldots,d_m)$ and $b=(r-m)/2$.
There is a noncanonical isomorphism
\[
 \mathcal Q_{\mathbf d}\simeq
 \mathbb G_m^{m-1}\times
 \Spec\bigl(K_\theta[z_{i,j}]^{\mu_{\nu_g}}\bigr),
\]
where the $b$ variables are indexed by $1\leqslant i\leqslant m$ and odd $1\leqslant j<d_i$, with weights $\nu_j$ for $\mu_{\nu_g}$.
In particular, if $g=1$ then $\mathcal Q_{\mathbf d}\simeq\mathbb G_m^{m-1}\times\mathbb A^b$.
Each stratum is geometrically integral and normal.
\end{prop}
\begin{proof}
Divide all weights in \eqref{eq:factorization-locus-quotient} by $q-1$, which preserves the weight-zero monomials.
The invertible leading coefficients have weights $\nu_{d_i}$, whose gcd is $\nu_g$ by the Euclidean algorithm.
A unimodular change of Laurent variables gives one variable $z$ of weight $\nu_g$ and $m-1$ variables of weight zero.
A monomial of weight $w$ in the lower coefficients can be made invariant by multiplying it by a power of $z$ if and only if $\nu_g$ divides $w$.
The required exponent is $-w/\nu_g$, which is additive in the exponents of the monomial.
This identifies the invariant ring with the indicated tensor product.
The description by monomials commutes with field extension.
Over an algebraic closure the finite group has order prime to the characteristic, and its invariant subring in a polynomial ring is an integrally closed domain.
This also proves the asserted normality.
\end{proof}

\subsection{The open torus and the boundary}

For $\mathbf d=(1,\ldots,1)$, write $f_i=\gamma_i\tau$.
By \eqref{eq:factorization-scalar-action},
\begin{equation}\label{eq:linear-factor-scalar-action}
    (\gamma_1,\ldots,\gamma_r)^\lambda
    =(\lambda^{q-1}\gamma_1,\ldots,\lambda^{q-1}\gamma_r).
\end{equation}
A Laurent monomial in the $\gamma_i$ is therefore invariant if and only if its exponents sum to zero.
Thus \eqref{eq:factorization-locus-quotient} gives
\begin{equation}\label{eq:linear-factor-torus}
    \mathcal Q_{(1,\ldots,1)}
    \simeq\Spec K_\theta[u_1^{\pm1},\ldots,u_{r-1}^{\pm1}],
    \qquad u_i=\gamma_i/\gamma_r .
\end{equation}

By Proposition~\ref{prop:factorization-loci}, this torus is locally closed in $\mathcal M_{r,\eta}$ and hence open in its closure.
To prove that its closure is all of $\mathcal M_{r,\eta}$, it suffices to show that every stratum with a nonlinear factor lies in the closure of a stratum with two more factors.

When the factorization type changes in a family, the individual factors may acquire poles.
We therefore deform their matrix product, replacing a factor of degree $d\geqslant3$ by three factors of degrees $1,d-2,1$ on the generic fiber.

\begin{lem}\label{lem:odd-specialization}
Let $f=\sum_{j\ {\rm odd}}c_j\tau^j$ have odd degree $d\geqslant3$.
There is a product of three alternating elementary matrices over $L((\varepsilon))$ with factor degrees $(1,d-2,1)$ whose entries are regular over $L[[\varepsilon]]$ and whose special fiber is $E_{21}(f)$.
The same holds for $E_{12}(f)$ with the two elementary matrices interchanged.
\end{lem}
\begin{proof}
Use the $q$-power Frobenius on the coefficient ring, so in particular $\tau\varepsilon=\varepsilon^q\tau$.
Set
\[
 A=\varepsilon^{-q}\tau,\qquad
 C=(c_1-\varepsilon^{-q})\tau,\qquad
 B=\sum_{\substack{1\leqslant j\leqslant d-2\\ j\ {\rm odd}}}
 b_j\varepsilon^{1+q^{j+1}}\tau^j,\qquad b_j^q=-c_{j+2}.
\]
The $b_j$ exist over $L$ and $b_{d-2}\ne0$.
Direct multiplication gives
\[
 E_{21}(A)E_{12}(B)E_{21}(C)=
 \begin{pmatrix}1+BC&B\\ A+C+ABC&1+AB\end{pmatrix}.
\]
For the summand indexed by $j$, the coefficients in $BC$ and $AB$ have $\varepsilon$-orders at least $1$ and $q^{j+2}$, respectively.
The coefficient contributed to $\tau^{j+2}$ in $ABC$ is
\[
 b_j^q\varepsilon^{q^{j+2}}
       (c_1-\varepsilon^{-q})^{q^{j+1}}
   =b_j^q\bigl(\varepsilon^{q^{j+2}}c_1^{q^{j+1}}-1\bigr).
\]
It specializes to $c_{j+2}$.
Since $A+C=c_1\tau$, the stated limit follows.
Conjugating by the matrix interchanging the two coordinates proves the other case.
\end{proof}

Applying this deformation to a single factor in an alternating product gives the following specialization of factorization strata.

\begin{thm}[Density and boundary components]\label{thm:all-rank-density}
If $\mathbf e$ is obtained from $\mathbf d$ by replacing one part $d\geqslant3$ by $(1,d-2,1)$, then
\[
 \mathcal Q_{\mathbf d}\subseteq\overline{\mathcal Q_{\mathbf e}}.
\]
For every $r$, $\mathcal M_{r,\eta}$ is geometrically irreducible of dimension $r-1$ with dense open torus $\mathcal Q_{(1,\ldots,1)}$.
For $r\geqslant3$ the reduced complement has exactly $r-2$ geometric irreducible components, all of codimension one.
They are the closures of the strata having one part $3$ and all other parts $1$.
For $r=1,2$ the complement is empty.
\end{thm}
\begin{proof}
Work over an algebraically closed extension of $K_\theta$.
Choose factors for any geometric point of $\mathcal Q_{\mathbf d}$ and replace the selected elementary matrix by the product in Lemma~\ref{lem:odd-specialization}.
The pattern still alternates, and all entries of the resulting product $\widehat W_\varepsilon$ are regular.
The coefficient of $\tau^r$ in its second row sum equals the leading coefficient $\Lambda_\varepsilon$ of the ordered product of its factors.
Indeed the sole term of degree $r$ uses every factor.
Its specialization is the original nonzero $\Lambda$, so $\Lambda_\varepsilon$ is a unit of $L[[\varepsilon]]$.
Consequently \eqref{eq:factorization-constants} gives regular units $\delta,k,\ell$, and \eqref{eq:recover-polynomials-rows} gives a regular family of candidate coefficients.
The equations of $\mathcal X_r$ hold after passage to an algebraic closure of the fraction field by Theorem~\ref{thm:B}.
They therefore hold in $L[[\varepsilon]]$ itself.
Passing to the coarse space gives the required specialization.
Since the original geometric point was arbitrary, this proves the inclusion.

Each replacement increases the number of parts by two.
Iteration ends at $(1,\ldots,1)$, so the open torus is dense after base change to an algebraic closure.
This proves geometric irreducibility and the dimension assertion.
Stopping one step earlier shows that every nonlinear stratum lies in the closure of a stratum with exactly one cubic factor and all other factors linear.
Such strata have $r-2$ parts, hence dimension $r-2$ by Proposition~\ref{prop:factorization-loci}.
They are geometrically irreducible by Proposition~\ref{prop:stratum-structure}.
Their closures lie in the closed complement and are distinct: two disjoint locally closed strata cannot both be dense in the same irreducible closed set.
No one of these closures contains another, by equality of dimensions.
There are $r-2$ possible positions for the cubic part.
\end{proof}

\begin{proof}[Proof of Theorem~\ref{thm:C}]
Proposition~\ref{prop:factorization-loci} gives the partition into locally closed reduced strata and their dimensions.
Proposition~\ref{prop:stratum-structure} proves geometric integrality and normality and gives the stated isomorphism.
The dimension is maximal precisely when $m=r$, that is, when all factors are linear.
By \eqref{eq:linear-factor-torus} and Theorem~\ref{thm:all-rank-density}, this stratum is a dense open torus.
\end{proof}

\begin{example}\label{ex:rank-five-boundary}
In rank five the three boundary components have dense strata of types $(3,1,1)$, $(1,3,1)$ and $(1,1,3)$.
The stratum of type $(5)$ is the quotient of $\mathbb A^2$ by $\mu_{\nu_5}$ with weights $1,\nu_3$.
Thus even the single-factor stratum can carry a nontrivial finite quotient in higher rank.
Theorem~\ref{thm:all-rank-density} places $\mathcal Q_{(5)}$ in the closure of $\mathcal Q_{(1,3,1)}$.
Theorem~\ref{thm:closure-order} will show that $\mathcal Q_{(5)}$ also lies in the closures of $\mathcal Q_{(3,1,1)}$ and $\mathcal Q_{(1,1,3)}$.
\end{example}

\section{Coefficient formulas and moduli coordinates}\label{sec:low-rank-moduli-coordinates}
The Laurent coordinates on the open torus in \eqref{eq:linear-factor-torus} are ratios of the coefficients of the linear factors.
In ranks at most four we determine when invariants formed from the coefficients of $P_\infty,P_0,Q_x,Q_y$ give coordinates on the individual strata.
On the rank-four torus the three invariants studied below separate geometric points, but the morphism they define is purely inseparable of degree $q^5$.

\subsection{Coefficient formulas and normalization}\label{subsec:coefficient-normalization}

Theorem~\ref{thm:B} expresses $\phi_x$ and $\phi_y$ as products of twisted polynomials.
Expanding these products in arbitrary rank gives, in particular, the condition on the ordered factors for $\phi_x$ to be monic.

Fix $\eta$ and $(f_1,\ldots,f_m)$ as in Theorem~\ref{thm:B}.
Let $W,k,\ell$ be as in \eqref{eq:alternating-factorization} and \eqref{eq:factorization-constants}, and put
\[
 \Lambda=\LC(f_1\cdots f_m),\qquad
 \Lambda^{\mathrm{rev}}=\LC(f_m\cdots f_1),\qquad (S_1,S_2)=(1,1)W^{-1}.
\]
By \eqref{eq:recover-polynomials-rows}, the row sums $R_1,R_2$ of $W$ satisfy
\begin{equation}\label{eq:matrix-coefficient-dictionary}
 R_1=\sum_{i=0}^{r-1}a_i\tau^i,\qquad
 \Delta_\eta^{-1}(R_2-R_1)=\tau^r+\sum_{i=0}^{r-1}A_i\tau^i.
\end{equation}
The column sums of $W^{-1}$ give the reverse polynomials.
Indeed, \eqref{eq:inverse-conjugate} yields
$(Q_x,Q_y)=(0,1)H^{-1}=(S_1,S_2)V_\eta^{-1}$, so
\begin{equation}\label{eq:inverse-column-recovery}
 Q_x=(S_1-S_2)\Delta_\eta^{-1},\qquad
 Q_y=(S_1\eta-S_2\eta^q)\Delta_\eta^{-1}.
\end{equation}
Here the scalars act on the right.
For $z=x,y$, write
\[
 Q_z=\sum_{i=0}^r Q_{z,i}\tau^i,\qquad
 \phi_z=\sum_{n=0}^{2r}C_{z,n}\tau^n .
\]
Setting $A_r=1$ and comparing coefficients in $\phi_z=Q_zP_\infty$ gives
\begin{equation}\label{eq:twisted-coefficient-convolution}
 C_{z,n}=\sum_{i=\max(0,n-r)}^{\min(n,r)}Q_{z,i}A_{n-i}^{q^i}
 \qquad(0\leqslant n\leqslant 2r).
\end{equation}

\begin{prop}\label{prop:coefficient-reconstruction}
The leading coefficients are
\begin{equation}\label{eq:leading-coefficient-from-factorization}
 \omega_x=C_{x,2r}=\frac{\Lambda^{\mathrm{rev}}}{\Delta_\eta k^{q^r}},
 \qquad C_{y,2r}=\eta^{q^r}\omega_x .
\end{equation}
In particular, the factors give a point of $\mathcal X_r^1$ if and only if
\[
 \Lambda^{q^r}\Lambda^{\mathrm{rev}}
 =\Delta_\eta^{q^r+1}
 \left(\frac{\theta-\eta}{\theta-\eta^q}\right)^{q^r}.
\]
\end{prop}
\begin{proof}
In $W^{-1}=\mathsf E_m(-f_m)\cdots\mathsf E_1(-f_1)\diag(k^{-1},\ell^{-1})$,
only the term using every factor has degree $r$, and it lies in the first column.
Thus $\LC(S_1)=(-1)^m\Lambda^{\mathrm{rev}}k^{-q^r}$ and $\deg_\tau S_2<r$.
Since $m\equiv r\pmod 2$ and $\Delta_\eta^q=-\Delta_\eta$, \eqref{eq:inverse-column-recovery} gives
\[
 \LC(Q_x)=(-1)^m\Lambda^{\mathrm{rev}}k^{-q^r}\Delta_\eta^{-q^r}
 =\frac{\Lambda^{\mathrm{rev}}}{\Delta_\eta k^{q^r}},
 \qquad \LC(Q_y)=\eta^{q^r}\LC(Q_x).
\]
Since $P_\infty$ is monic, $\LC(\phi_z)=\LC(Q_z)$ for $z=x,y$.
Substituting $k$ from \eqref{eq:factorization-constants} into $\omega_x=1$ gives the criterion.
\end{proof}

For any $\lambda \in L^{\times}$ satisfying $\lambda^N=\omega_x^{-1}$ with  $N=q^{2r}-1$, scalar conjugation gives the normalized representative
\begin{equation}\label{eq:monic-from-factors}
 \phi_z^\lambda=\sum_{i=0}^{2r}\lambda^{q^i-1}C_{z,i}\tau^i
 \quad(z=x,y),\qquad
 \LC(\phi_x^\lambda)=1,\quad \LC(\phi_y^\lambda)=\eta^{q^r}.
\end{equation}

\subsection{Scalar weights and the coordinate criterion}\label{subsec:scalar-weights}

Two normalizing scalars differ by an element of $\mu_N$.
Thus a regular function of the normalized coefficients descends to the quotient of Proposition~\ref{prop:coarse-moduli-quotient} precisely when it is $\mu_N$-invariant.
For the invariant rings associated with the coefficient ring $\Fq[T]$, see
\cite{Potemine04}*{Section~2} and \cite{BR16}*{Proposition~1.1 and Remark~1.3}.

On $\mathcal X_r^1$, put $\widetilde\phi=I_\infty*\phi$.
By \eqref{eq:ideal-factorization} and \eqref{eq:branch-leading-ratio},
\begin{equation}\label{eq:normalized-reverse-polynomials}
 Q_x=\widetilde\phi_{I_\infty},\qquad Q_y=\eta^{q^r}\widetilde\phi_{I_0},\qquad
 \widetilde\delta:=\partial Q_x=\frac{x(\theta)}{\delta}.
\end{equation}
The last equality follows from $\phi_x=Q_xP_\infty$.
In parallel with \eqref{eq:first-block-candidates}, write
\[
 Q_x=\tau^r+\sum_{i=0}^{r-1}\widetilde A_i\tau^i,\qquad
 Q_y-\eta^{q^r}Q_x=\sum_{i=0}^{r-1}\widetilde a_i\tau^i .
\]
In particular $\widetilde A_0=\widetilde\delta$ and
$\widetilde a_0=(\theta-\eta^{q^r})\widetilde\delta$.

For $\lambda\in\mu_N$, cancellation of $P_\infty^\lambda$ on the right in
$\phi_z^\lambda=Q_z^\lambda P_\infty^\lambda$ gives
$Q_z^\lambda=\lambda^{-1}Q_z\lambda^{q^r}$ by \eqref{eq:ideal-polynomials-scalar-action}.
Taking coefficients and using \eqref{eq:coefficient-scalar-weights} gives the following weights modulo $N$.
\begin{equation}\label{eq:normalized-weight-table}
 \begin{array}{c|cccc}
 c&A_i,\ a_i&\delta&\widetilde A_i,\ \widetilde a_i&\widetilde\delta\\ \hline
 \operatorname{wt}(c)&q^i-q^r&1-q^r&q^{r+i}-1&q^r-1
 \end{array}
\end{equation}

On a torus the character lattice distinguishes two conditions on these invariants, generation of the Laurent ring and separation of geometric points.
For the description of split tori by their character groups, see \cite{Milne17}*{Theorem~12.9(a)}.

\begin{lem}\label{lem:character-test}
Let $J_i=\kappa_i \boldsymbol{u}^{\boldsymbol{\alpha}_i}$ for $1\leqslant i\leqslant n$, where $\boldsymbol{u} = (u_1,\ldots,u_n)$ and $u_1,\ldots,u_n$ are Laurent coordinates on a split torus, $\kappa_i\in K_\theta^\times$ and $\boldsymbol{\alpha}_i\in\mathbb Z^n$.
Let $E=(\alpha_{ij})$ have rows $\boldsymbol{\alpha}_i$ and put $p=\operatorname{char}K_\theta$.
The $J_i$ are Laurent coordinates if and only if $|\det E|=1$.
They separate geometric points if and only if $|\det E|$ is a power of $p$, including $1$.
If $\det E\ne0$, the induced morphism of varieties is finite locally free of degree $|\det E|$.
\end{lem}
\begin{proof}
After dividing by the constants, unimodular changes of coordinates reduce $E$ to Smith normal form.
A zero diagonal entry leaves one coordinate undetected.
Each positive entry $a$ gives the finite free map $u\mapsto u^a$ of degree $a$, which is injective on geometric points exactly when $a$ is a power of $p$.
The product of the entries is $|\det E|$.
\end{proof}

\subsection{Coefficient invariants on the open torus in ranks one through four}\label{subsec:open-torus-invariants}

For $f_i=\gamma_i\tau$, multiplication in the two orders gives
\begin{equation}\label{eq:linear-factor-leading-products}
 \Lambda=\prod_{i=1}^r\gamma_i^{q^{i-1}},\qquad
 \Lambda^{\mathrm{rev}}=\prod_{i=1}^r\gamma_i^{q^{r-i}}.
\end{equation}
On $\mathcal X_r^1$ the identity $k^{q^r}=\Lambda^{\mathrm{rev}}/\Delta_\eta$ from
\eqref{eq:leading-coefficient-from-factorization} allows us to express the invariants in the ratios $u_i$.
We retain $\nu_j=(q^j-1)/(q-1)$.

\subsubsection{Rank one}\label{subsubsec:rank-one-torus}
Here $\Lambda=\Lambda^{\mathrm{rev}}=\gamma_1$.
Substituting \eqref{eq:factorization-constants} into $\omega_x=1$ gives
\begin{equation}\label{eq:rank-one-normalization}
 \delta^{q+1}=\frac{1}{(\theta-\eta^q)(\theta^q-\eta^q)}.
\end{equation}
The map $\lambda\mapsto\lambda^{1-q}$ sends $\mu_{q^2-1}(L)$ onto $\mu_{q+1}(L)$.
Thus the roots form one orbit, as expected from $\mathcal M_{1,\eta}\simeq\Spec K_\theta$.

\subsubsection{Rank two}\label{subsubsec:rank-two-torus}
The only type is $(1,1)$, with torus coordinate $u=\gamma_1/\gamma_2$.
Taking the row sums of $W=\diag(k,\ell)E_{21}(\gamma_1\tau)E_{12}(\gamma_2\tau)$ gives
\begin{equation}\label{eq:rank-two-coefficient-dictionary}
 a:=a_1=k\gamma_2,\qquad A_1=\frac{\ell\gamma_1-k\gamma_2}{\Delta_\eta},
 \qquad \delta=\frac{\Delta_\eta}{(\theta-\eta^q)\gamma_1\gamma_2^q}.
\end{equation}
Since $x(\theta)=((\theta-\eta)(\theta-\eta^q))^{-1}$, we obtain
\begin{equation}\label{eq:rank-two-normalized-invariant}
 J_1:=\widetilde\delta^q a^{\nu_2}
 =x(\theta)^q\delta^{-q}\bigl(\delta(\theta-\eta)\gamma_2\bigr)^{q+1}
 =\frac{\Delta_\eta(\theta-\eta)}{(\theta-\eta^q)^{q+1}}\,u^{-1}.
\end{equation}
In particular, $K_\theta[J_1^{\pm1}]=K_\theta[u^{\pm1}]$.

On the branch $\eta=\zeta^q$ there is a direct comparison with the rank-two family of Hu--Huang \cite{HuHuang24}*{Theorem~4.4 and Lemma~4.6}.
Write $\lambda,\nu$ for their parameters and $j=\lambda^{q^2+1}/\nu$ for the invariant of Hu--Zhu \cite{HZ25}*{Theorem~2.3}, with the structural variable evaluated at $\theta$.
Then
\begin{equation}\label{eq:rank-two-j-comparison}
 u=-\frac{\eta^{q+1}}{\Delta_\eta(\theta-\eta^q)}\,j .
\end{equation}
Indeed, in this normalization
\[
 \delta=\nu\lambda^{q-1},\qquad
 \nu^{q+1}=-\frac{1}{(\theta-\eta^q)(\theta-\eta)^q}.
\]
The identity $\widetilde\beta-\widetilde\alpha=\lambda$ in their notation gives $\eta\lambda$ as the coefficient of $\tau$ in $Q_y-\eta Q_x$.
Since $\tau\eta^q=\eta\tau$, this is also the coefficient of $\tau$ in $S_1=Q_y-Q_x\eta^q$.
Computing it from the first column of $W^{-1}$ gives $-\gamma_1 k^{-q}=\eta\lambda$.
Consequently $\gamma_1=-\eta\lambda k^q$.
Substitution in $\delta(\theta-\eta^q)\gamma_1\gamma_2^q=\Delta_\eta$ gives
$\gamma_2^q=(\Delta_\eta/\eta)\lambda^{-q^2}$,
so $\gamma_2=-(\Delta_\eta/\eta^q)\lambda^{-q}$.
Their ratio gives \eqref{eq:rank-two-j-comparison}.

\subsubsection{Rank three}\label{subsubsec:rank-three-torus}
Put $u=\gamma_1/\gamma_3$ and $v=\gamma_2/\gamma_3$.
The first row of $\widehat W$ is
$(1+\gamma_2\gamma_3^q\tau^2,\gamma_2\tau)$.
The coefficient of $\tau$ in the second column sum of $W^{-1}$ comes from the single upper triangular factor $E_{12}(-\gamma_2\tau)$ of $\widehat W^{-1}$.
Since $\tau\eta=\eta^q\tau$ and $\eta^{q^3}=\eta^q$, the coefficient of $\tau$ in $S_2=Q_y-Q_x\eta$ is $\widetilde a_1$.
Together with the first row of $\widehat W$, this gives
\begin{equation}\label{eq:rank-three-coefficient-dictionary}
 a:=a_1=k\gamma_2,\qquad b:=a_2=k\gamma_2\gamma_3^q,\qquad
 \widetilde a:=\widetilde a_1=-\gamma_2\ell^{-q}.
\end{equation}
The functions
\begin{equation}\label{eq:rank-three-normalized-weights}
 J_1=\widetilde a\,b^{-q^2\nu_2},\qquad J_2=b^{q\nu_3}\delta
\end{equation}
have weights $q^6-1$ and $-(q^6-1)$ by \eqref{eq:normalized-weight-table}, so both descend to the torus.

\begin{prop}\label{prop:rank-three-invariant-coordinates}
The functions $J_1,J_2$ are Laurent coordinates on $\mathcal Q_{(1,1,1)}$. More precisely,
\begin{equation}\label{eq:rank-three-invariant-coordinates}
 \begin{aligned}
 J_1&=\kappa_1 u^qv^{1-q},&
 \kappa_1&=\frac{(\theta-\eta^q)^{q^2}}{\Delta_\eta(\theta-\eta)^{q^2}},\\
 J_2&=\kappa_2 u^{-q-1}v^q,&
 \kappa_2&=-\frac{\Delta_\eta^2(\theta-\eta)^{q^2+q}}{(\theta-\eta^q)^{q^2+q+1}}.
 \end{aligned}
\end{equation}
\end{prop}
\begin{proof}
Substitute \eqref{eq:rank-three-coefficient-dictionary} into \eqref{eq:rank-three-normalized-weights}.
Using $k^{q^3}=\Lambda^{\mathrm{rev}}/\Delta_\eta$ once in each expression and then \eqref{eq:factorization-constants} gives
\[
 \begin{aligned}
 J_1/\kappa_1&=\Lambda^{q^2+q}(\Lambda^{\mathrm{rev}})^{-1}
     \gamma_2^{1-q^2\nu_2}\gamma_3^{-q^3\nu_2},\\
 J_2/\kappa_2&=\Lambda^{-q^2-q-1}\Lambda^{\mathrm{rev}}
     \gamma_2^{q\nu_3}\gamma_3^{q^2\nu_3}.
 \end{aligned}
\]
Expanding the products by \eqref{eq:linear-factor-leading-products} gives \eqref{eq:rank-three-invariant-coordinates}.
The exponent matrix has determinant $q^2-(q-1)(q+1)=1$.
Indeed, with $j_i=J_i/\kappa_i$ the inverse is
\begin{equation}\label{eq:rank-three-inverse-coordinates}
 u=j_1^qj_2^{q-1},\qquad v=j_1^{q+1}j_2^q .
\end{equation}
\end{proof}

\subsubsection{Rank four}\label{subsubsec:rank-four-torus}
Right multiplication by $E_{12}(\gamma_4\tau)$ sends a row $(P,Q)$ to $(P,Q+P\gamma_4\tau)$.
Applying this to the first row of the rank-three product gives
\begin{equation}\label{eq:rank-four-coefficient-dictionary}
 a:=a_1=k(\gamma_2+\gamma_4),\qquad
 b:=a_2=k\gamma_2\gamma_3^q,\qquad
 c:=a_3=b\gamma_4^{q^2}.
\end{equation}
Since $c/b=\gamma_4^{q^2}$ and $k=\delta(\theta-\eta)$, the contribution of $\gamma_4$ to $a^{q^2}$ cancels in
\begin{equation}\label{eq:rank-four-e-dictionary}
 \varepsilon_4:=a^{q^2}-(\theta^{q^2}-\eta)\delta^{q^2}\frac cb
 =(k\gamma_2)^{q^2}.
\end{equation}
In particular $b,c,\varepsilon_4$ are units on this locus.
Set
\begin{equation}\label{eq:rank-four-normalized-invariants}
 J_1=\varepsilon_4c^{-\nu_3},\qquad
 J_2=bc^{q\nu_6},\qquad J_3=\widetilde\delta c^{-q\nu_4}.
\end{equation}
The two terms of $\varepsilon_4$ have the same weight $q^2(q-q^4)$.
By \eqref{eq:normalized-weight-table}, the three weights in \eqref{eq:rank-four-normalized-invariants} are
$0,-q^2(q^8-1),q^8-1$, respectively.

\begin{prop}\label{prop:rank-four-invariant-map}
On $\mathcal Q_{(1,1,1,1)}$, the invariants in \eqref{eq:rank-four-normalized-invariants} define a finite purely inseparable morphism to $\mathbb G_m^3$ of degree $q^5$.
They separate geometric points but do not form a system of Laurent coordinates.
\end{prop}
\begin{proof}
Put $u_i=\gamma_i/\gamma_4$ for $1\leqslant i\leqslant3$.
Write $j_i=J_i/\kappa_i$, where
\[
 \begin{aligned}
 \kappa_1&=\left(\frac{\theta-\eta^q}{\Delta_\eta(\theta-\eta)}\right)^{q+1},\\
 \kappa_2&=\Delta_\eta^{-1}
    \left(\frac{\Delta_\eta(\theta-\eta)}{\theta-\eta^q}\right)^{q\nu_6+1-q^6},\\
 \kappa_3&=(\theta-\eta)^{-1}
    \left(\frac{\theta-\eta^q}{\Delta_\eta(\theta-\eta)}\right)^{q\nu_4-q^4}.
 \end{aligned}
\]
In the three monomials the factors involving $k$ and $\widetilde\delta$ are, respectively,
$k^{-q-1}$, $k^{q\nu_6+1}$ and $\widetilde\delta k^{-q\nu_4}$.
In the second use $k^{q^6}=(\Lambda^{\mathrm{rev}}/\Delta_\eta)^{q^2}$, and in the third use
$k^{-q^4}=\Delta_\eta/\Lambda^{\mathrm{rev}}$ and $\widetilde\delta=\Lambda/(\Delta_\eta(\theta-\eta))$.
Substituting \eqref{eq:factorization-constants} for the remaining powers of $k$ gives
\begin{equation}\label{eq:rank-four-exponent-calculation}
 \begin{aligned}
 j_1&=\Lambda^{q+1}\gamma_2^{-q-1}\gamma_3^{-q\nu_3}\gamma_4^{-q^2\nu_3},\\
 j_2&=(\Lambda^{\mathrm{rev}})^{q^2}\Lambda^{q^6-q\nu_6-1}
       \gamma_2^{q\nu_6+1}\gamma_3^{q(q\nu_6+1)}\gamma_4^{q^3\nu_6},\\
 j_3&=(\Lambda^{\mathrm{rev}})^{-1}\Lambda^{q\nu_4+1-q^4}
       \gamma_2^{-q\nu_4}\gamma_3^{-q^2\nu_4}\gamma_4^{-q^3\nu_4}.
 \end{aligned}
\end{equation}
By \eqref{eq:linear-factor-leading-products}, the four exponents in each row sum to zero.
Hence $j_i=\prod_{j=1}^3u_j^{\alpha_{ij}}$, where
\begin{equation}\label{eq:rank-four-character-lattice}
 E=(\alpha_{ij})=\begin{pmatrix}
 q+1&q^2-1&-q\\
 -q^4-q^3-q^2-q-1&q^4+1&q^3+q\\
 q^2+q+1&-q^2&-q
 \end{pmatrix},\qquad \det E=q^5.
\end{equation}
Lemma~\ref{lem:character-test} gives the degree and the two assertions about coordinates and geometric points.
Finally, $\operatorname{adj}(E)E=q^5I_3$ gives
$u_i^{q^5}=\prod_{h=1}^3j_h^{\operatorname{adj}(E)_{ih}}$, proving pure inseparability.
\end{proof}

\subsection{Boundary strata in ranks three and four}\label{subsec:low-rank-boundary}

The remaining types are $(3)$ in rank three and $(1,3),(3,1)$ in rank four.
In each case write the cubic factor as $b_1\tau+b_3\tau^3$, with $b_3\ne0$.
The weights of $b_1,b_3$ under scalar conjugation are $q-1,q^3-1$ by \eqref{eq:factorization-scalar-action}.
The boundary coordinates below are invariant under the full scalar action and require no normalization.

\subsubsection{The cubic stratum in rank three}\label{subsubsec:rank-three-cubic}
Here $R_1=k$ and $R_2=\ell(1+b_1\tau+b_3\tau^3)$.
In particular $b=a_2=0$, so the formula for $J_1$ in \eqref{eq:rank-three-normalized-weights} has zero denominator and $J_2$ vanishes.
A monomial $b_1^i b_3^j$ with $i\geqslant0$ and $j\in\mathbb Z$ is invariant exactly when $i+\nu_3j=0$.
Thus
\begin{equation}\label{eq:rank-three-cubic-invariant-ring}
 K_\theta[b_1,b_3^{\pm1}]^{\mathbb G_m}=K_\theta[z],
 \qquad z=J_1^{(3)}=\frac{b_1^{\nu_3}}{b_3}.
\end{equation}
Since $\ell b_3=\Delta_\eta$ and $A_1=b_1/b_3$, this gives the coordinate
\begin{equation}\label{eq:rank-three-cubic-coefficient-invariant}
 z=A_1^{\nu_3}\left(\frac{\Delta_\eta}{\delta(\theta-\eta^q)}\right)^{\nu_3-1}
 \quad\text{on }\mathcal Q_{(3)}\simeq\mathbb A^1 .
\end{equation}
By \eqref{eq:factorization-automorphism-group} the automorphism group is $\mu_{q^3-1}$ at $z=0$ and $\mu_{q-1}$ elsewhere.

\subsubsection{The two cubic strata in rank four}\label{subsubsec:rank-four-cubic}
Let $\alpha\tau$ be the linear factor, with $\alpha\ne0$.
For either order the substitution $b_1=\alpha v$, $b_3=\alpha^{\nu_3}z$ gives
\begin{equation}\label{eq:rank-four-cubic-invariant-ring}
 K_\theta[\alpha^{\pm1},b_1,b_3^{\pm1}]^{\mathbb G_m}
 =K_\theta[v,z^{\pm1}],\qquad
 v=\frac{b_1}{\alpha},\quad z=\frac{b_3}{\alpha^{\nu_3}} .
\end{equation}
Indeed, $v$ and $z$ have weight zero and $\alpha$ has nonzero weight.
The two strata are therefore both isomorphic to $\mathbb A^1\times\mathbb G_m$.

Their expressions in the ideal coefficients depend on the order of the factors.
Since $R_1=k(1+f_2)$ and $R_2=\ell(1+f_1+f_1f_2)$, the odd coefficients of $R_2$ come from $f_1$ alone.
With $a=a_1$, $b=a_2$, $c=a_3$, we obtain $b=0$ and
\begin{equation}\label{eq:rank-four-cubic-coefficient-recovery}
 \begin{array}{c|cc|cc}
 \mathbf d&a&c&a+\Delta_\eta A_1&c+\Delta_\eta A_3\\ \hline
 (1,3)&kb_1&kb_3&\ell\alpha&0\\
 (3,1)&k\alpha&0&\ell b_1&\ell b_3
 \end{array}
\end{equation}
Thus \eqref{eq:rank-four-e-dictionary} divides by zero on both strata.
The expression for $J_2$ in \eqref{eq:rank-four-normalized-invariants} vanishes on both, and that for $J_3$ is defined only on $(1,3)$.

Solving the two rows of \eqref{eq:rank-four-cubic-coefficient-recovery} for $v,z$ gives
\begin{equation}\label{eq:rank-four-cubic-J-coordinates}
 \begin{aligned}
 J_1^{(1,3)}&=\frac{\ell a}{k(a+\Delta_\eta A_1)},&
 J_2^{(1,3)}&=\frac{\ell^{\nu_3}c}{k(a+\Delta_\eta A_1)^{\nu_3}},\\
 J_1^{(3,1)}&=\frac{k(a+\Delta_\eta A_1)}{\ell a},&
 J_2^{(3,1)}&=\frac{\Delta_\eta k^{\nu_3}A_3}{\ell a^{\nu_3}}.
 \end{aligned}
\end{equation}
Here $k=\delta(\theta-\eta)$ and $\ell=\delta(\theta-\eta^q)$.
The denominators are units on the indicated strata since $a+\Delta_\eta A_1=\ell\alpha$ on $(1,3)$ and $a=k\alpha$ on $(3,1)$.
For each type $\mathbf d$ the displayed pair equals $(v,z)$ and hence classifies geometric isomorphism classes within that stratum.

The same calculations give defining equations for the reduced boundary strata in ranks three and four.
In both ranks $b$ is nonzero on the open torus by \eqref{eq:rank-three-coefficient-dictionary} and \eqref{eq:rank-four-coefficient-dictionary}.
The row sums used above are valid before normalization, so on $\mathcal X_r$ the reduced boundary strata are
\[
 \begin{aligned}
 r=3:\quad &\mathcal X_{(3)}=V(b)_{\mathrm{red}},\\
 r=4:\quad &\mathcal X_{(1,3)}=V(b,c+\Delta_\eta A_3)_{\mathrm{red}},
 \qquad \mathcal X_{(3,1)}=V(b,c)_{\mathrm{red}} .
 \end{aligned}
\]
Intersecting with $\mathcal X_r^1$ and applying the finite quotient of Proposition~\ref{prop:coarse-moduli-quotient} shows that each of these strata has closed image.
In particular, the two components of the rank-four boundary are disjoint.

The resulting coordinates on the individual strata are summarized below.
\begin{equation}\label{eq:low-rank-factorization-loci}
 \begin{array}{c|c|c|c}
 r&\mathbf d&\mathcal Q_{\mathbf d}&\text{coordinates}\\ \hline
 1&(1)&\Spec K_\theta&\text{---}\\
 2&(1,1)&\mathbb G_m&J_1\\
 3&(1,1,1)&\mathbb G_m^2&J_1,J_2\\
  &(3)&\mathbb A^1&J_1^{(3)}\\
 4&(1,1,1,1)&\mathbb G_m^3&u_1,u_2,u_3\\
  &(1,3)&\mathbb A^1\times\mathbb G_m&J_1^{(1,3)},J_2^{(1,3)}\\
  &(3,1)&\mathbb A^1\times\mathbb G_m&J_1^{(3,1)},J_2^{(3,1)}
 \end{array}
\end{equation}
On the rank-four torus the index $q^5$ in \eqref{eq:rank-four-character-lattice} prevents the three $J_i$ from replacing the $u_i$.
On the boundary the two isomorphic strata are distinguished by the position of the cubic factor.

\section{Chains of vector bundles and factorization strata}\label{sec:pole-filtrations}

With respect to the cyclic basis of the motive, the first modification of $\mathcal E_0$ already distinguishes the two rank-four boundary strata in \eqref{eq:low-rank-factorization-loci}.
In arbitrary rank, the Frobenius action on a periodic chain of vector bundles recovers all the ordered factors, as asserted in Theorem~\ref{thm:D}.
We then use sections vanishing at $[\infty]$ and $[0]$ to determine which partial sums of their degrees can occur under specialization.

\subsection{The periodic chain and its global sections}\label{subsec:periodic-chain-sections}

Work over an algebraically closed extension $L$ of $K_\theta$ and fix the branch $\eta$.
Put $C=\PP^1_L$ and $U=C\setminus\{[\eta],[\eta^q]\}=\Spec\A_L$.
For a rank-$r$ Drinfeld module $\phi$ on this branch, use the cyclic basis of Proposition~\ref{prop:cyclic-basis} to define, inside $\K_L\otimes_{\A_L}M_\phi$,
\begin{equation}\label{eq:initial-pole-bundle}
 \mathcal E_0=\bigoplus_{j=0}^{r-1}\OO_C\tau^j\s,\qquad
 \mathcal E_n=\sum_{j=0}^{r-1+n}\OO_C\tau^j\s\quad(n\geqslant0).
\end{equation}
These sheaves are coherent and torsion-free, hence locally free on $C$, and all restrict to $\widetilde M_\phi$ on $U$.
The generic Frobenius induces injections
\[
 \Phi_n:\mathcal E_n^{(1)}\longrightarrow\mathcal E_{n+1},
 \qquad 1\otimes\tau^j\s\longmapsto\tau^{j+1}\s .
\]
In the indexing of elliptic sheaves in \cite{Wiedmann05}*{Definition~5.1, Theorem~5.10 and Corollary~5.19}, our initial bundle corresponds to index $r-1$.

By \eqref{eq:motive-relation}, the first new section has a simple pole at $[\eta]$,
\begin{equation}\label{eq:first-pole-relation}
 \tau^r\s=-\sum_{i=0}^{r-1}A_i\tau^i\s+\frac{B_\eta\s}{t-\eta},
 \qquad B_\eta=\eta(P_0-P_\infty).
\end{equation}
Indeed, $B_\eta\s$ is a nonzero section of the trivial bundle $\mathcal E_0$ since $a_0=(\theta-\eta)\delta\ne0$.

\begin{prop}\label{prop:periodic-pole-chain}
For $n\geqslant0$ there are exact sequences
\begin{align}
 0&\longrightarrow\mathcal E_n\longrightarrow\mathcal E_{n+1}
   \longrightarrow\kappa([\eta^{q^n}])\longrightarrow0,\label{eq:pole-chain-inclusion}\\
 0&\longrightarrow\mathcal E_n^{(1)}\xrightarrow{\Phi_n}\mathcal E_{n+1}
   \longrightarrow\kappa([\theta])\longrightarrow0,\label{eq:pole-chain-frobenius}
\end{align}
where $\kappa(P)$ denotes the residue field viewed as a skyscraper sheaf.
Moreover,
\begin{equation}\label{eq:pole-chain-sections}
 H^0(C,\mathcal E_n)=\bigoplus_{j=0}^{r-1+n}L\,\tau^j\s,\qquad
 \mathcal E_{n+2r}=\mathcal E_n([\eta]+[\eta^q]).
\end{equation}
\end{prop}
\begin{proof}
The generators in \eqref{eq:initial-pole-bundle} give
$\mathcal E_{n+1}=\mathcal E_n+\Phi_n(\mathcal E_n^{(1)})$.
Since $\Phi_n$ restricts to $\Phi_{n-1}$, it induces a surjection
\begin{equation}\label{eq:pole-chain-recurrence}
 (\mathcal E_n/\mathcal E_{n-1})^{(1)}
 \longrightarrow \mathcal E_{n+1}/\mathcal E_n
 \qquad(n\geqslant1).
\end{equation}
The first quotient has length one by \eqref{eq:first-pole-relation}, so all successive quotients have length at most one.
Each step adds at most one global section, while freeness over $L\{\tau\}$ gives $r+n$ independent sections of $\mathcal E_n$.
Hence
\[
 r+n\leqslant h^0(C,\mathcal E_n)\leqslant h^0(C,\mathcal E_0)+n=r+n.
\]
The iterates form a basis of global sections, every quotient has length one, and \eqref{eq:pole-chain-recurrence} is an isomorphism.
The supports alternate starting at $[\eta]$, proving \eqref{eq:pole-chain-inclusion}.

It follows that $\deg\mathcal E_n=n$.
The cokernel of $\Phi_n$ has length one by the degree difference, and its restriction to $U$ already has length one at $[\theta]$ by Proposition~\ref{prop:frobenius-cokernel}.
This proves \eqref{eq:pole-chain-frobenius}.
Finally, $1,x$ generate $\OO_C([\eta]+[\eta^q])$.
Since $x\tau^j\s=\tau^j\phi_x\s$ and $\deg_\tau\phi_x=2r$,
\[
 \mathcal E_n([\eta]+[\eta^q])=\mathcal E_n+x\mathcal E_n\subseteq\mathcal E_{n+2r}.
\]
The two bundles have the same degree, so equality holds.
\end{proof}

For the converse in Theorem~\ref{thm:D}, we specify the data retained in a periodic chain.
We consider nested rank-$r$ bundles $\mathcal E_n$ for $n\geqslant0$ in a common generic fiber, with inclusions and Frobenius maps satisfying \eqref{eq:pole-chain-inclusion} and \eqref{eq:pole-chain-frobenius}.
The maps $\Phi_n$ are induced by one Frobenius-semilinear operator $\tau$ on that fiber.
We require $\mathcal E_{n+2r}=\mathcal E_n([\eta]+[\eta^q])$ inside the rational sections and distinguish a section $\s$ for which $\s,\ldots,\tau^{r-1}\s$ form a global basis of $\mathcal E_0$.
Isomorphisms preserve $\s$ and commute with the inclusions and Frobenius maps.

These conditions already imply the generation and section formulas in \eqref{eq:initial-pole-bundle} and \eqref{eq:pole-chain-sections}.
Indeed, the two cokernels have disjoint supports, so $\mathcal E_{n+1}=\mathcal E_n+\Phi_n(\mathcal E_n^{(1)})$.
Induction gives the stated generators, and the new generator $\tau^{r+n}\s$ has nonzero image in the length-one quotient.
It thus adds exactly one independent global section at each step.
By periodicity every section on $U$ extends to some $\mathcal E_n$, whence
\begin{equation}\label{eq:chain-cyclic-module}
 M=\Gamma(U,\mathcal E_0)=\bigcup_{n\geqslant0}H^0(C,\mathcal E_n)
 =\bigoplus_{j\geqslant0}L\tau^j\s=L\{\tau\}\s .
\end{equation}

The points $[\infty]$ and $[0]$ used in Section~\ref{sec:from-Drinfeld} now single out two lines of sections.
For $\epsilon\in\{\infty,0\}$, evaluation at $[\epsilon]$ is surjective on $H^0(C,\mathcal E_n)$ since $\mathcal E_0$ is trivial and the modifications occur away from $[\epsilon]$.
In particular, $H^0(C,\mathcal E_1(-[\epsilon]))$ is a line disjoint from $H^0(C,\mathcal E_0)$ except at zero.
Write $P_\epsilon\s$ for its unique element with $P_\epsilon$ monic of degree $r$.
For the chain of $\phi$, the ideal polynomials have exactly this property by \eqref{eq:motive-relation} and \eqref{eq:tphi_Iinfty}.

\begin{lem}\label{lem:chain-vanishing-sections}
For $n\geqslant1$ and $\epsilon\in\{\infty,0\}$,
\begin{equation}\label{eq:chain-vanishing-sections}
 H^0(C,\mathcal E_n(-[\epsilon]))
 =\bigoplus_{j=0}^{n-1}L\tau^jP_\epsilon\s .
\end{equation}
Moreover, $tP_\infty\s=\eta P_0\s$ and $\eta\,\partial P_0=\theta\,\partial P_\infty\ne0$.
\end{lem}
\begin{proof}
The kernel of evaluation has dimension $n$.
As $[\epsilon]$ is fixed by Frobenius, the displayed iterates vanish there.
Their degrees $r,\ldots,r+n-1$ are distinct, proving \eqref{eq:chain-vanishing-sections}.

Multiplication by $t$ carries the line for $[\infty]$ to the line for $[0]$.
Also $(t-\eta)P_\infty\s$ lies in $H^0(C,\mathcal E_0)$, since the factor $t-\eta$ cancels the possible pole at $[\eta]$ and $P_\infty\s$ vanishes at $[\infty]$.
Comparison of the coefficients of $\tau^r\s$ gives $tP_\infty\s=\eta P_0\s$.
At $[\theta]$ the class of $\s$ generates the cokernel of $\Phi_0$, since the other frame vectors are in its image.
Reducing the identity in this cokernel gives $\theta\,\partial P_\infty=\eta\,\partial P_0$.
If $\partial P_\infty=0$, we can write $P_\infty\s=\tau v$ with $v\in H^0(C,\mathcal E_0)$ since $L$ is perfect.
Since $\Phi_0$ is an isomorphism at $[\infty]$, $v$ vanishes there. A section of the trivial bundle $\mathcal E_0$ vanishing at one point is zero, a contradiction.
\end{proof}

\subsection{Geometric reconstruction of the ordered factors}\label{subsec:geometric-reconstruction}

The case $n=1$ of Lemma~\ref{lem:chain-vanishing-sections} recovers the initial sections in Theorem~\ref{thm:D}.
Choose $\s'=P_\infty\s$ and write $\delta=\partial P_\infty$, $k=(\theta-\eta)\delta$ and $\ell=(\theta-\eta^q)\delta$.
Since $t\s'=\eta P_0\s$ and $\eta\,\partial P_0=\theta\delta$, the two normalizations are
\begin{equation}\label{eq:chain-normalization}
 \ell h_0\s=(t-\eta^q)\s'=(\eta P_0-\eta^qP_\infty)\s,\qquad
 k h_1\s=(t-\eta)\s'=\eta(P_0-P_\infty)\s .
\end{equation}
In particular, $\partial h_0=\partial h_1=1$, and rescaling $\s'$ before normalization does not change either section.
As $P_0$ and $P_\infty$ are monic of degree $r$, we have $\deg_\tau h_0=r>\deg_\tau h_1$.
Eliminating $\s'$ gives
\begin{equation}\label{eq:chain-symmetric-relation}
 \frac{t-\eta}{\theta-\eta}\,h_0\s
 =\frac{t-\eta^q}{\theta-\eta^q}\,h_1\s .
\end{equation}

The exchange of the two poles by Frobenius forces the exponents used in reducing $h_0,h_1$ to be odd.
To see this, we use the vanishing condition at $[\infty]$ over a full period.

\begin{lem}\label{lem:chain-odd-reduction}
The normalized polynomials $h_0,h_1$ determine a unique sequence of nonzero odd twisted polynomials $f_1,\ldots,f_m$ satisfying
\begin{equation}\label{eq:continuant-recurrence}
 h_{i-1}=f_i h_i+h_{i+1}\quad(1\leqslant i\leqslant m),
 \qquad h_m=h_{m+1}=1 .
\end{equation}
If $d_i=\deg_\tau f_i$ and $D_i=d_1+\cdots+d_i$, with $D_0=0$, then
$\deg_\tau h_i=r-D_i$ for $0\leqslant i\leqslant m$ and $D_m=r$.
\end{lem}
\begin{proof}
For $u=\eta,\eta^q$, periodicity gives
\[
 \frac{\s}{t-u}\in H^0(C,\mathcal E_{2r}(-[\infty]))
   =\bigoplus_{j=0}^{2r-1}L\tau^j\s'.
\]
Multiply by $t-u$ and use $(t-u)\tau^j\s'=\tau^j((t-u^{q^j})\s')$.
Writing $L\{\tau^2\}$ for the subring of even polynomials, we obtain from
\eqref{eq:chain-normalization} and \eqref{eq:chain-cyclic-module}
\begin{equation}\label{eq:alternating-spans}
 1\in L\{\tau^2\}h_0+L\{\tau^2\}\tau h_1,\qquad
 1\in L\{\tau^2\}h_1+L\{\tau^2\}\tau h_0 .
\end{equation}

The two conditions are preserved by interchanging the polynomials and by replacing $(A,B)$ by $(A-fB,B)$ for any odd $f$.
Indeed, $f\in L\{\tau^2\}\tau$ and $\tau f\in L\{\tau^2\}$, so the replacement and its inverse preserve both sums in \eqref{eq:alternating-spans}.
Both constant terms remain one.
For any resulting pair $A,B$ with $\deg_\tau A>0$, the degrees cannot have the same parity.
Otherwise the polynomials $\tau^{2j}A$ and $\tau^{2j+1}B$ for $j\geqslant0$ would all have distinct positive degrees, so their $L$-span could not contain $1$.

At stage $i$ put $A=h_{i-1}$ and $B=h_i$, with $\deg_\tau A>\deg_\tau B$.
As long as $e=\deg_\tau A-\deg_\tau B>0$, cancel the leading term by
\[
 A\longleftarrow A-\frac{\LC(A)}{\LC(B)^{q^e}}\,\tau^e B .
\]
By the preceding argument each such $e$ is odd, and the exponents strictly decrease.
The sum of the multipliers is $f_i$, and the remainder is $h_{i+1}$.
Its degree is less than $\deg_\tau h_i$ unless both polynomials are constant, in which case both equal $1$.
Thus the process terminates, and $d_i=\deg_\tau h_{i-1}-\deg_\tau h_i$ gives the stated degrees.

In any solution of \eqref{eq:continuant-recurrence}, backward induction from the two terminal values gives
$\deg_\tau h_{i-1}>\deg_\tau h_i$ for $1\leqslant i\leqslant m$.
There is at most one odd multiplier that leaves a remainder of degree at most $\deg_\tau h_i$.
Indeed, the difference of two distinct such multipliers would have positive degree, whereas its product with $h_i$ would have degree at most $\deg_\tau h_i$.
Thus every step, including the stopping point, is forced.
\end{proof}

For the inverse construction, the two terminal values in \eqref{eq:continuant-recurrence} allow us to verify the generation criterion of Proposition~\ref{prop:generation-criterion}.

\begin{prop}\label{prop:chain-from-factors}
Let $f_1,\ldots,f_m$ be nonzero odd twisted polynomials of total degree $r$ and define $h_0,\ldots,h_{m+1}$ by \eqref{eq:continuant-recurrence} in descending order.
Then \eqref{eq:chain-symmetric-relation} determines a periodic chain with Frobenius and distinguished generator, unique up to isomorphism.
Its restriction to $U$ is the motive of a rank-$r$ Drinfeld module on the branch $\eta$.
\end{prop}
\begin{proof}
Backward induction gives $\partial h_i=1$ for every $i$,
$\deg_\tau h_0=r>\deg_\tau h_1$ and $\LC(h_0)=\LC(f_1\cdots f_m)$.
On the free $\A_L$-module with basis $\s,\tau\s,\ldots,\tau^{r-1}\s$, use
\eqref{eq:chain-symmetric-relation} to define $\tau^r\s$, extending $\tau$ semilinearly.
To check the resulting companion relation, put $\Delta_\eta=\eta-\eta^q$ and take
\[
 \ell=\frac{\Delta_\eta}{\LC(h_0)},\qquad
 k=\ell\frac{\theta-\eta}{\theta-\eta^q},\qquad
 P_\infty=\frac{\ell h_0-kh_1}{\Delta_\eta},
 \qquad P_0=P_\infty+\eta^{-1}kh_1 .
\]
Both polynomials are monic of degree $r$, and
$\partial P_\infty=\ell/(\theta-\eta^q)\ne0$,
$\eta\,\partial P_0=\theta\,\partial P_\infty$.
Equation~\eqref{eq:chain-symmetric-relation} is equivalent to
\begin{equation}\label{eq:chain-initial-fractions}
 P_\infty\s=\frac{\ell h_0\s}{t-\eta^q}
            =\frac{k h_1\s}{t-\eta}.
\end{equation}
Since $\deg_\tau(kh_1)<r$ and $(t-\eta)^{-1}\in\A_L$, this gives the companion relation \eqref{eq:motive-relation} over $\A_L$ with $B_\eta=kh_1$ and $c_0=(\partial P_\infty)(\theta-t)/(t-\eta)$.
Lemma~\ref{lem:lattice-effective} therefore gives an effective motive of rank $r$ and dimension one.

Both fractions in \eqref{eq:chain-initial-fractions} belong to $L\{\tau\}\s$.
For $u=\eta$ when $i$ is odd and $u=\eta^q$ when $i$ is even, semilinearity and the odd powers in $f_i$ give
\begin{equation}\label{eq:chain-fraction-recurrence}
 \frac{h_{i+1}\s}{t-u^q}
 =\frac{h_{i-1}\s}{t-u^q}-f_i\left(\frac{h_i\s}{t-u}\right).
\end{equation}
Induction up to $i=m$ gives both $\s/(t-\eta)$ and $\s/(t-\eta^q)$ in $L\{\tau\}\s$, since $h_m=h_{m+1}=1$.
As $(t-u)^{-1}=y-u^qx$, it follows that $x\s,y\s\in L\{\tau\}\s$.
Propositions~\ref{prop:generation-criterion} and~\ref{prop:drinfeld-reconstruction} now give the Drinfeld module, and Lemma~\ref{lem:identify-first-blocks} identifies its branch and its ideal polynomials.

Proposition~\ref{prop:periodic-pole-chain} supplies the required chain.
In any other chain satisfying \eqref{eq:chain-symmetric-relation} with the same polynomials, this relation gives the same image of $\tau^{r-1}\s$ under $\tau$.
Matching the two cyclic frames therefore intertwines Frobenius on the generic fibers.
By \eqref{eq:initial-pole-bundle} it identifies every bundle in the two chains.
\end{proof}

\begin{proof}[Proof of Theorem~\ref{thm:D}]
Equations~\eqref{eq:chain-initial-fractions} and \eqref{eq:chain-normalization} show that the constructed chain returns the initial pair $h_0,h_1$.
Lemma~\ref{lem:chain-odd-reduction} then recovers the given sequence.
Starting with a chain instead, the same normalized pair gives \eqref{eq:chain-symmetric-relation}, so uniqueness in Proposition~\ref{prop:chain-from-factors} recovers the chain.

It remains to identify the sequence with that of Theorem~\ref{thm:B}.
Reading \eqref{eq:continuant-recurrence} backwards gives
\[
 \begin{pmatrix}h_1\\h_0\end{pmatrix}
 =\mathsf E_1(f_1)\cdots\mathsf E_m(f_m)
  \begin{pmatrix}1\\1\end{pmatrix}.
\]
By \eqref{eq:chain-normalization} and $t\s'=\eta P_0\s$, the row sums $R_1,R_2$ of $W$ are $kh_1,\ell h_0$, respectively.
Thus $W$ and $\diag(k,\ell)\mathsf E_1(f_1)\cdots\mathsf E_m(f_m)$ have the same row sums.
Their diagonal entries are even and their off-diagonal entries odd, so \eqref{eq:parity-matrix} gives equality.
Uniqueness in Proposition~\ref{prop:alternating-factorization} concludes the proof.
\end{proof}

Equation~\eqref{eq:pole-chain-inclusion} specifies the pole at each step of the chain.
The polynomials $h_i$ also determine the directions of the modifications.
During the first period, $\mathcal E_n\subseteq\mathcal E_0([\eta]+[\eta^q])$ by \eqref{eq:pole-chain-sections}.
At a step $n$ supported at $[u]$, we say that $v\in H^0(C,\mathcal E_0)$ represents the new direction if $v/(t-u)$ is a section of $\mathcal E_n$ whose class generates $\mathcal E_n/\mathcal E_{n-1}$.

\begin{prop}\label{prop:modification-directions}
The ordered blocks
\[
 \mathcal B_i=(\tau^jh_i\s)_{0\leqslant j<d_i}\qquad(1\leqslant i\leqslant m)
\]
together form a basis of $H^0(C,\mathcal E_0)$.
The successive directions in the first period are represented by
\[
 \mathcal B_1,\ldots,\mathcal B_m,\quad \mathcal B_m,\ldots,\mathcal B_1,
\]
with the order within each block unchanged.
More precisely, $\tau^jh_i\s$ occurs at steps $D_{i-1}+j+1$ and $2r-D_i+j+1$, once at each pole.
\end{prop}
\begin{proof}
Write $\deg_\tau(P\s)=\deg_\tau P$.
By Lemma~\ref{lem:chain-odd-reduction}, the degrees in $\mathcal B_i$ run from $r-D_i$ to $r-D_{i-1}-1$.
Thus the first $i$ blocks contain one vector of each degree from $r-D_i$ to $r-1$.
Taking $i=m$ proves the basis assertion.

For $0\ne v\in H^0(C,\mathcal E_0)$ and $u\in\{\eta,\eta^q\}$, the section $v/(t-u)$ belongs to $M$ by \eqref{eq:chain-cyclic-module}.
By \eqref{eq:pole-chain-sections} it first belongs to $H^0(C,\mathcal E_n)$ at
\[
 n=\deg_\tau\left(\frac{v}{t-u}\right)-r+1.
\]
Its class is then nonzero and hence generates the length-one quotient, which is supported at $[u]$ since the section is regular elsewhere.

Both fractions in \eqref{eq:chain-initial-fractions} have degree $r$.
For $u=\eta$ when $i$ is odd and $u=\eta^q$ when $i$ is even, induction in \eqref{eq:chain-fraction-recurrence} gives
\[
 \deg_\tau\left(\frac{h_i\s}{t-u}\right)=r+D_{i-1}.
\]
Indeed, multiplication by $f_i$ raises this degree to $r+D_i$, strictly above the degree of the other term.
Applying $\tau^j$ replaces $u$ by $u^{q^j}$ and raises the degree by $j$.
Thus for $v=\tau^jh_i\s$ one of the two fractions has degree $r+D_{i-1}+j<2r$.
To compute the other, use
\[
 \frac{v}{t-\eta}-\frac{v}{t-\eta^q}=(\eta-\eta^q)xv .
\]
Since $x(P\s)=P\phi_x\s$ and $\deg_\tau\phi_x=2r$, the right side has degree $3r-D_i+j\geqslant2r$.
Hence the fraction at the other pole has degree $3r-D_i+j$.
Subtracting $r-1$ from the two degrees gives the asserted steps.
As $j$ increases, these run through $D_{i-1}+1,\ldots,D_i$ and $2r-D_i+1,\ldots,2r-D_{i-1}$, respectively.
\end{proof}

\begin{example}\label{ex:modification-directions}
When all factors are linear, the first $r$ directions are represented by $h_1\s,\ldots,h_r\s$ and the next $r$ by the same vectors in reverse order.
For a single factor, as in types $(3)$ and $(5)$, the cyclic basis $\s,\tau\s,\ldots,\tau^{r-1}\s$ occurs twice in the same order.

For the two rank-four boundary strata in \eqref{eq:low-rank-factorization-loci}, we have $h_2=1$.
The first representative $h_1\s=k^{-1}(t-\eta)\s'$ has degree $3$ for type $(1,3)$ and $1$ for type $(3,1)$.
The following table gives a representative at each step.
\[
 \begin{array}{c|c|cc}
 n&\text{pole}&(1,3)&(3,1)\\ \hline
 1&[\eta]&h_1\s&h_1\s\\
 2&[\eta^q]&\s&\tau h_1\s\\
 3&[\eta]&\tau\s&\tau^2h_1\s\\
 4&[\eta^q]&\tau^2\s&\s\\
 5&[\eta]&\s&\s\\
 6&[\eta^q]&\tau\s&h_1\s\\
 7&[\eta]&\tau^2\s&\tau h_1\s\\
 8&[\eta^q]&h_1\s&\tau^2h_1\s
 \end{array}
\]
For the three rank-five types with a cubic factor in Example~\ref{ex:rank-five-boundary}, let $i$ be its position.
The block $(h_i\s,\tau h_i\s,\tau^2h_i\s)$ then begins at steps $i$ and $9-i$.
\end{example}

\subsection{Closure relations among the strata}\label{subsec:closure-order}

For a type $\mathbf d=(d_1,\ldots,d_m)$, write $\mathcal C(\mathbf d)=\{D_1,\ldots,D_{m-1}\}$ for the set of proper partial sums, called the cuts of $\mathbf d$.
Thus $\mathbf e$ refines $\mathbf d$ precisely when $\mathcal C(\mathbf d)\subseteq \mathcal C(\mathbf e)$.
In the first half of the period, the cuts mark the ends of the first $m-1$ blocks in Proposition~\ref{prop:modification-directions}.
To follow the cuts under specialization, we detect them using the two spaces of sections in Lemma~\ref{lem:chain-vanishing-sections}.

\begin{prop}\label{prop:cut-sections}
For a module of type $\mathbf d$ and $1\leqslant n<r$, we have $n\in \mathcal C(\mathbf d)$ if and only if
\begin{equation}\label{eq:cut-sections}
\begin{aligned}
 H^0(C,\mathcal E_n)
 ={}&\bigoplus_{j=0}^{r-n-1}L\tau^j\s\\
    &\oplus H^0(C,\mathcal E_n(-[\infty]))
     \oplus H^0(C,\mathcal E_n(-[0])) .
\end{aligned}
\end{equation}
Consequently the union of the strata having a cut at $n$ is open in both the coefficient scheme and the coarse moduli space.
\end{prop}
\begin{proof}
Let $v$ be one of the first $n$ vectors in Proposition~\ref{prop:modification-directions}, and let $[u]$ be the pole at the corresponding step.
Then $v/(t-u)$ is a section of $\mathcal E_n$ vanishing at $[\infty]$.
Multiplication by $t$ gives a section of the same bundle vanishing at $[0]$.
Hence
\begin{equation}\label{eq:cut-span}
 v=t\frac{v}{t-u}-u\frac{v}{t-u}
 \in H^0(C,\mathcal E_n(-[0]))+H^0(C,\mathcal E_n(-[\infty])) .
\end{equation}

If $n=D_i$, the first $n$ vectors form the complete blocks $\mathcal B_1,\ldots,\mathcal B_i$.
Their degrees are $r-n,\ldots,r-1$ in some order, so they complement the first summand of \eqref{eq:cut-sections} in $H^0(C,\mathcal E_0)$.
Since $\mathcal E_0$ is trivial and agrees with $\mathcal E_n$ at $[\infty]$, evaluation there gives
\[
 H^0(C,\mathcal E_n)=H^0(C,\mathcal E_0)\oplus H^0(C,\mathcal E_n(-[\infty])) .
\]
Thus the three summands in \eqref{eq:cut-sections} span $H^0(C,\mathcal E_n)$.
Their dimensions add up to $r+n$, so the sum is direct.

If $D_{i-1}<n<D_i$, the first $n$ vectors include $h_i\s$, the first vector of $\mathcal B_i$.
Its degree $r-D_i<r-n$ places it in the first summand of \eqref{eq:cut-sections}.
By \eqref{eq:cut-span} it also belongs to the sum of the other two, so the sum is not direct.

By \eqref{eq:pole-chain-sections} and \eqref{eq:chain-vanishing-sections}, the direct sum condition is equivalent to linear independence of the $r+n$ twisted polynomials
\begin{equation}\label{eq:cut-polynomials}
 \tau^j\ (0\leqslant j<r-n),\qquad
 \tau^jP_\infty,\ \tau^jP_0\ (0\leqslant j<n).
\end{equation}
The determinant of the coefficient vectors in \eqref{eq:cut-polynomials} in the monomial basis is regular on $\mathcal X_r$.
Its nonvanishing defines the asserted open locus there.
The cut condition is invariant under scalar conjugation by \eqref{eq:factorization-scalar-action}.
On $\mathcal X_r^1$ its complement is therefore closed and a union of geometric fibers of the finite quotient in Proposition~\ref{prop:coarse-moduli-quotient}.
Its image is closed and is precisely the complement of the required locus in $\mathcal M_{r,\eta}$.
\end{proof}

Proposition~\ref{prop:cut-sections} shows that specialization can remove cuts but cannot introduce new ones.
We now show that every coarsening into odd parts occurs.
All closures below are taken over $L$ with their reduced structures.

\begin{thm}[Closure relations]\label{thm:closure-order}
For compositions $\mathbf d,\mathbf e$ of $r$ into positive odd parts, the following conditions are equivalent.
\begin{enumerate}[label=\textup{(\roman*)},leftmargin=2.5em]
\item $\mathcal Q_{\mathbf d}$ meets $\overline{\mathcal Q_{\mathbf e}}$.
\item $\mathcal C(\mathbf d)\subseteq \mathcal C(\mathbf e)$.
\item $\mathcal X_{\mathbf d}\subseteq\overline{\mathcal X_{\mathbf e}}$.
\item $\mathcal Q_{\mathbf d}\subseteq\overline{\mathcal Q_{\mathbf e}}$.
\end{enumerate}
In particular,
\[
 \overline{\mathcal Q_{\mathbf d}}
 =\bigcup_{\mathbf d\text{ refines }\mathbf e}\mathcal Q_{\mathbf e}.
\]
\end{thm}

\begin{proof}
If $n$ is a cut of $\mathbf d$, the open locus of Proposition~\ref{prop:cut-sections} contains $\mathcal Q_{\mathbf d}$.
Under (i) it must meet $\mathcal Q_{\mathbf e}$, so $n$ is a cut of $\mathbf e$.
This proves (ii). The same argument on $\mathcal X_r$ shows that every type occurring on $\overline{\mathcal X_{\mathbf e}}$ has all its cuts in $\mathcal C(\mathbf e)$.

To prove (ii) $\Rightarrow$ (iii), we first explain how to insert a specialization of a single factor into a longer product.
Fix all factors except one of odd degree $n$.
In place of its elementary matrix insert the normalized matrix $\widehat W$ of a variable point of $\mathcal X_n$, conjugating by the matrix interchanging the two coordinates if the original factor was upper triangular.
Every composition of $n$ into odd parts has odd length, so the alternation is preserved at both ends.

This insertion defines a morphism to $\mathcal X_r$.
Indeed, the product has regular entries and the coefficient of degree $r$ in its second row sum is a unit, since only the term using all factors contributes at each geometric point.
Thus \eqref{eq:factorization-constants} and \eqref{eq:recover-polynomials-rows} apply regularly.
The equations of $\mathcal X_r$ hold on geometric points, which suffices since $\mathcal X_n$ is geometrically reduced.
To see this, restriction embeds the reduced ring $\mathscr R_n$ into the finite product of the coordinate rings of the strata of Proposition~\ref{prop:factorization-loci}.
This injection persists under extension of scalars and each stratum is geometrically reduced.
On $\mathcal X_{(n)}$ the insertion simply varies the original factor.

It remains to show that $\mathcal X_{(n)}$ lies in the closure of every stratum of $\mathcal X_n$ for odd $n$.
We argue by induction on $n$, starting with $n=1$.
Suppose first that $n=a+b+c$ with $a,b,c$ positive and odd.
Writing $1^a$ for $a$ consecutive ones, put
\[
 Z=\overline{\mathcal X_{(1^a,b,1^c)}}\subseteq\mathcal X_n .
\]
Apply the induction hypothesis in rank $n-2$ to $(1^{a-1},b,1^{c-1})$ and insert between two linear factors.
This gives $\mathcal X_{(1,n-2,1)}\subseteq Z$.
The deformation of Lemma~\ref{lem:odd-specialization}, applied before taking the quotient as in Theorem~\ref{thm:all-rank-density}, then gives $\mathcal X_{(n)}\subseteq Z$.

To isolate the type $(a,b,c)$ inside $Z$, observe that for a point of type $(e_1,\ldots,e_m)$ in $\mathcal X_n$,
\begin{equation}\label{eq:outer-degrees}
 \deg_\tau\widehat W_{11}=n-e_1,\qquad
 \deg_\tau\widehat W_{22}=n-e_m .
\end{equation}
For $m>1$ the unique products of maximal degree in these entries are $f_2\cdots f_m$ and $f_1\cdots f_{m-1}$, respectively.
For $m=1$ both entries are $1$.
Let $Y\subseteq Z$ be the reduced closed locus defined by
\[
 \deg_\tau\widehat W_{11}\leqslant n-a,\qquad
 \deg_\tau\widehat W_{22}\leqslant n-c .
\]
Only even powers up to $n-1$ occur in the diagonal entries, so the two bounds impose at most $(a-1)/2+(c-1)/2$ equations.
By Proposition~\ref{prop:factorization-loci}, $Z$ is irreducible of dimension $(n+a+1+c)/2$.
Krull's height theorem therefore gives, for every irreducible component $Y'$ of $Y$,
\[
 \dim Y'\geqslant\frac{n+a+1+c}{2}-\frac{a-1}{2}-\frac{c-1}{2}
 =\frac{n+3}{2}.
\]

By Proposition~\ref{prop:cut-sections}, all cuts on $Z$ lie in $\{1,\ldots,a\}\cup\{a+b,\ldots,n-1\}$.
On $Y$, \eqref{eq:outer-degrees} gives $e_1\geqslant a$ and $e_m\geqslant c$, so every cut lies in $[a,a+b]$.
Only $a$ and $a+b$ remain possible.
The number of cuts is even since $m$ is odd, leaving only the types $(n)$ and $(a,b,c)$.
The stratum $\mathcal X_{(n)}$ lies in $Y$ and is closed by the cut criterion.
Its dimension $(n+1)/2$ is strictly smaller than the lower bound for $\dim Y'$, so it contains no component of $Y$.
Thus $\mathcal X_{(a,b,c)}$ is dense in $Y$ and
\[
 \mathcal X_{(n)}\subseteq Y\subseteq\overline{\mathcal X_{(a,b,c)}} .
\]

For a composition with more than three parts, keep its first two parts and group the others into a single odd part of degree less than $n$.
The three-part case, followed by induction and insertion in the last part, proves the claim.
Under (ii), each part of $\mathbf d$ is the sum of an odd number of consecutive parts of $\mathbf e$.
Applying the claim to each part in turn proves (iii).
The morphism $\mathcal X_r\to\mathcal M_{r,\eta}$ is continuous and maps each stratum onto the corresponding stratum on geometric points.
Hence (iii) implies (iv), which implies (i) by nonemptiness.
\end{proof}

Returning to Example~\ref{ex:rank-five-boundary}, the three rank-five boundary types have only one common coarsening, namely $(5)$.
Theorem~\ref{thm:closure-order} therefore gives
\[
 \bigl(\overline{\mathcal Q_{(3,1,1)}}\cap\overline{\mathcal Q_{(1,3,1)}}
 \cap\overline{\mathcal Q_{(1,1,3)}}\bigr)_{\mathrm{red}}=\mathcal Q_{(5)} .
\]
This intersection has codimension two in $\mathcal M_{5,\eta}$ by Proposition~\ref{prop:factorization-loci} and Theorem~\ref{thm:all-rank-density}.

\end{document}